\documentclass[11pt,oneside]{article}
\usepackage{authblk}
\usepackage{amsthm, amsmath, amssymb, bbm, mathtools}
\usepackage{graphicx, wrapfig, caption, subcaption}
\graphicspath{ {./img/} }
\allowdisplaybreaks

\def\E{\mathbb{E}}
\def\R{\mathbb{R}}
\def\N{\mathbb{N}}

\def\P{\mathbb{P}}

\newcommand*\dd{\mathop{}\!\mathrm{d}}
\DeclareMathOperator{\spn}{span}
\DeclareMathOperator{\nul}{nul}
\DeclareMathOperator{\rank}{rank}
\allowdisplaybreaks

\newtheorem{theorem}{Theorem}[section]
\newtheorem{definition}{Definition}[section]
\newtheorem*{assumption*}{Assumption}
\newtheorem{remark}{Remark}[section]
\newtheorem{lemma}{Lemma}[section]

\title{Optimality in stochastic hypergraph matching II: general-weighted hypergraphs}
\author{Doan Dai Nguyen, Ana Bu\v{s}i\'{c}}
\affil{Inria and DI ENS, École Normale Supérieure\\PSL University, Paris, France}
\date{December 25, 2026}

\begin{document}
	\maketitle
	\begin{abstract}
		Given the abundant examples of stochastic matching models on weighted hypergraphs, the problem of minimising long-term average cost plays a crucial role. Whilst maximising the reward is relatively well understood, little is known about cost minimisation.
		
		One of the succesful approaches in this direction is workload relaxation, with which asymptotically optimal policies were constructed for stochastic matching on bipartite graphs \cite{Busic2015} and general graphs \cite{Nguyen2026c}. However, the analysis depends crucially on the notion of bottleneck arose stability criterion called \texttt{NCOND}. As the usual interpretation is purely combinatorial, so is the analysis, which proves difficult to generalise. 
		
		In this work, equiped with a generalisation of \texttt{NCOND} \cite{Nguyen2026d}, we avoid this combinatorial approach to extend the argument analytically. This gives an asymptotically optimal matching policy with bounded regret for stochastic matching on general-weight hypergraphs with batch arrivals. The optimality is with respect to some heavy-traffic regime generalising that of the graph case.
	\end{abstract}
	
	\section{Introduction}

This article is the second in a series on optimality in stochastic matching on hypergraphs. In particular, we focus on finding an asymptotically optimal policy with respect to averarage cost criterion, where the asymptotics is to be understood within a heavy traffic regime analogous to the one commonly studied in queueing theory, whose definition will be precised later.

\subsection{The case of graphs}

To motivate this problem, we first recall how stochastic matching captures many real-life applications. A typical example is living-donor transplant, where patients in need of organ donation come with someone they know, for instance family members, friends, or colleagues, who is willing to donate the desired organ, forming an donor-patient pair. However, due to biological incompatibilities, such as blood types, antibodies, or sizes, the donation within a pair is not possible, but can be mitigated by exchanging with another pair, where the patient on one receives the organ of the other, and vice versa \cite{Roth2007}.

We can model this by associating a vertex with each category of donor-patient pairs according to the biological characteristics, and an edge between two vertices whenever two categories are biologically compatible. This gives us a matching graph $G$; a family of Poisson processes $\mu$ models the random arrivals, which, together with $G$, forms a stochastic \emph{graph} matching model $(G, \mu)$. Upon arrival, the donor-patient pairs wait in the buffer to be matched with another pair. Oftentimes, as there are more than one matching possible, we need to decice which matchings to be realised, if any, by specificying a matching policy.

The first question is to determine whether $(G, \mu)$ is stabilisable, meaning that at any moment, our matching policy can guarantee finite waiting time. Assuming it is the case, the next question is to minimise the waiting time. By Little's law, this is equivalent to minimising average queue length, which is a special case of average cost criterion.

\subsection{Generalisation to hypergraphs}

The same idea of organ exchange can be generalised to three or more pairs. In this case, an ``edge'' of $G$ contains more than two vertices, meaning it becomes a hyperedge, and $G$, a hypergraph. We call $(G, \mu)$ a stochastic hypergraph matching model, but beside this difference, the setting remains the same.

Nonetheless, having more than two parties participating in an exchange opens up many more possibilities. In case of living-donor transplant, Roth, S\"{o}nnez, and \"{U}nver have shown that with three-parties exchange, one reduces significantly the waiting time, and this improvement cannot be achieved by considering bilateral exchanges alone \cite{Roth2007}.

Furthermore, in many other applications, multi-party exchange is an intrinsic property of the system and cannot be otherwised modelled. In case of player matching for online games, three or more players are required to form a team \cite{Veron2014}. In case of ride-sharing, multiple rides might be necessary to cover a long journey \cite{Teubner2015}. In case of assembly-to-order system, a product might need multipe parts before being assembled \cite{Gurvich2014}. In these examples, we seek to minimise the average waiting time of players or passengers, or the average storage cost.

Other generalisations are possible, such as weighted matchings or batch arrivals. In case of online games, gamers may also arrive as a group, and more than one player of a given position or role might be needed to form a team. In case of ride-sharing, multiple passengers may arrive at once as a group, and whilst some modes of transportation accommodate large groups, other options may require splitting the group, and thus multiple concurrent rides for the same passage. In case of assembly-to-order system, a product might require more than one part of a given type, and the arrivals are typically in large bulks, such as in containers or trucks.

\subsection{Literature review}

Whilst the generalisation of the model seems straightforward, that of the analysis is not. As such, compared with the graph case \cite[Section 1.2]{Nguyen2026c}, much less is knwon for the hypergraph case.

Even regarding the question of stability, whilst the graph case has been long understood and established \cite{Busic2013, Mairesse2016, Comte2021}, the hypergraph case has been an open problem until very recently \cite{Rahme2021, Nguyen2026, Nguyen2026a, Nguyen2026b, Nguyen2026d, Mathieu2026}.

The question of finding optimal policies is more nuanced.

On the other hand, optimality in the sense of reward maximisation has been relatively well-understood: this was first adressed by Nazari and Stolyar \cite{Nazari2019}, though the optimality criterion is not the usual average-cost criterion in stochastic game theory. The latter was addressed by Gupta \cite{Gupta2024} and Kerimov et al. \cite{Kerimov2024, Kerimov2025, Kerimov2026}, under (various not-necessarily-equivalent versions of) a criterion called General Position Condition, wherewith they characterised the lower bound using an associated parameter called General Position Gap. This bound was then asymptotically obtained with bounded hindsight regret whilst assuming to know the arrival rates; this last restriction was later removed via a primal-dual policy by Wei et al. \cite{Wei2023}. However, General Position Condition does not follow from the stability \cite[Section 6.4.1]{Comte2021}.

On the other hand, aside from this series, little is known about cost minimisation. In this regard, Mathieu \cite[Proposition 6.4]{Mathieu2026} gave a matching policy with an explicit bound on the average cost, which was then shown to be optimal up to a multiplicative constant \cite[Corollary 5.5]{Mathieu2026}; as the optimal cost may grow unbounded, so may the potential regret.

\subsection{Contributions and organisation}

Whilst we have establised asymptotic average-cost optimality for graphs \cite{Nguyen2026c}, the main obstacle in generalising the proofs to the case of hypergraphs has been the the lack of a stability criterin analogous to \texttt{NCOND} for graphs. In the graph case, the application of workload relaxation technique relies crucially on the notion of bottleneck, which is intrinsic to \texttt{NCOND} and cannot be found in any other known stability criteria.

Fortunately, we have found and proven such an analogue of \texttt{NCOND} for hypergraphs, which is of independent interest and the subject of a separated article \cite{Nguyen2026d}.

In this artile, armed with this new technique, we define an appropriate generalisation of bottleneck. Using the framework of workload relaxation \cite{Meyn2007}, we extend the analysis in the first papaer of the series to the case of hypergraphs. 

Unfortunately, two main difficulties remain: one regarding establishing the lower bound, and the other, the upper bound.

On the one hand, whilst generalising the bottleneck is straightforward, doing so for the analysis of workload process $W$, which provides a lower bound for the cost, is not. Issues arise when we have to increase $W$, which in the graph case, translates to realisation of matching of some types. However, in the hypergraph case, it might take more than one step to realise a matching, and the analysis of workload process, which has been only for one step, now needs to be generalised.

On the other hand, the asymptotically optimal policy that we constructed in the graph case \cite[Section 4]{Nguyen2026c} uses \texttt{NCOND} extensively, and in many ways, greedy (though strictly speaking, it is \emph{not} a greedy policy). The fact that greedy policies are not necessarily stable in the hypergraph case means the policy construction must now be different.

This article is organised as follow:
\begin{itemize}
	\item In Section \ref{section: bottleneck}, we recall the generalisation \texttt{HYP-NCOND} of \texttt{NCOND} from the graph case. This gives a natural definition of bottleneck and the assumptions for the heavy-traffic regime under which we carry out our analysis. Some important implications on the structure of the matching hypergraph $G$ and the arrival rate $\mu$ are also derived.
	
	\item In Section \ref{section: lower bound}, we apply the workload relaxation to obtain a lower bound on the average cost. In doing so, we slightly extend the usual technique to overcome the first aforementioned difficulty (Lemma \ref{lemma: bound on eta_1^*}). This gives some conditions on which matching types should be realised should we aim for optimality.
\end{itemize}

Regarding the upper bound, we split the analysis into three Sections.

\begin{itemize}
	\item In Section \ref{section: non-idling}, we show how to construct a policy satisfying the conditions as suggested by the workload relaxation. To decouple this part from the rest of the analysis, we reserve a size-bounded portion of the buffer, which simplifies the next step, at the cost of an additional $O(1)$ regret.
	
	\item In Section \ref{section: cost inefficiency}, we show how to construct a policy where the workload process effectively tracks the actual cost. As the policy is also optimal in the viewpoint of workload process, this gives the desired asymptotically optimal policy in terms of actual cost.
	
	\item In Section \ref{section: policy construction}, we summarise the analysis and formally define our matching policy. We also show that it is constructive and effectively implementable in polynomial time.
\end{itemize}

Aside from the aforementioned, Section \ref{section: preliminaries} introduces notations and our setting before giving the formal statement of the main result, and Section \ref{section: conclusion} concludes with some final remarks.
	\section{Preliminaries}
\label{section: preliminaries}

We adapt the setting used in the study of stability \cite[Section 2]{Nguyen2026a}, with the additional notion of cost function and average cost optimality.

\subsection{Matching models}

We first have a hypergraph $G = (V, E)$ on a finite set $V$ of item classes. The finite set of hyperpedges $E$ denotes the matching types, where by abuse of notation, we see $G$ as a subset of $V \times E$ and write $(u, e) \in G$ if $u \in e$ and $e \in E$. For each such pair, we assign a weight $e_u = G_{u, e}$, which is non-zero if and only if $(u, e) \in G$. By abuse of notation, we also see $G$ as a matrix in $\R^{V \times E}$.

In what follows, for two arbirary vectors $x$ and $y$ in $\R^V$, we may sometimes write $x_y = \langle x, y\rangle = \sum_{u \in V} x_u y_u$. Most often, we interpret a given hyperedge $e \in E$ as the vector $(e_u)_{u \in V}$, so that $x_e = \sum_{u \in e} x_u e_u$.

We equip $G$ with a distribution $\mu$ on $\R_{\geq 0}^V \setminus \{0\}$. For convenience, we denote
\[
	\mu_v = \int_{\R_{\geq 0}^V} a_v \dd \mu(a),
\]
and
\[
	\mu^2_v = \int_{\R_{\geq 0}^V} a_v^2 \dd \mu(a),
\]
as well as
\[
	\|\mu_1\| = \int_{\R_{\geq 0}^V} \|a\|_1 \dd \mu(a) = \sum_{v \in V} \mu_v,
\]
and
\[
	\|\mu_2\|_2^2 = \int_{\R_{\geq 0}^V} \|a\|_2^2 \dd \mu(a) = \sum_{v \in V} \mu_v^2.
\]
which we will assume to be finite. These are standard assumptions for stability \cite{Nguyen2026a, Nguyen2026d}, but as remarked, this will lead to the order of optimal average cost to be ``large'', inconsistent with the classical setting on graphs \cite[Section 5.2]{Nguyen2026d}. An assumption that we have used implicitly in the classical setting, which we will make explicit in this article, is that $\mu$ has finite third moment, meaning
\[
	\|\mu_2\|_3^3 = \int_{\R_{\geq 0}^V} \|a\|_3^3 \dd \mu(a) < \infty.
\]
By abuse of notation, whenever the context is clear, we may sometimes also interpret $\mu$ as a vector in $\R_{\geq 0}^V$, given by $\mu = (\mu_v)_{v \in V}$.

Last but not least, we have a buffer, denoted by the stochastic process $Z = (Z_v(t))_{v \in V, t \in \R_{\geq 0}}$ where $Z_v(t)$ denotes the quantity of class-$v$ items in the buffer at time $t$; note that this number needs not be integer or even rational, as the matching weights and the support of $\mu$ (and more precisely, that of the marginal distribution of $\mu$ on the $v$-coordinate) may contain irrational numbers.

Now we formally describe the dynamics of the matching model: we have an initial buffer $Z(0)$ at time $t = 0$. Then, at time $t$, a tuple $A(t) = (A_v(t))_{v \in V}$ is drawn i.i.d according to $\mu$, denoting the arriving batch: for each $v \in V$, there are $A_v(t)$ items arriving. The current quantity of class-$v$ items is now $B_v(t) = Z_v(t-1) + A_v(t)$.

We can then choose to realise some matchings, and in particular, $m_e(t)$ type-$e$ matchings. This collectively gives a vector $m(t) = (m_e(t))_{e \in E} \in \N^E$, and the number of matched class-$v$ items is thus $M_v(t) = \sum_{e \in E} m_e(t) e_v$. The realised matchings, if any, must be feasible, in the sense that for all $v \in V$, we have $M_v(t) \leq B_v(t)$; however, we can always choose not to realise any matchings, meaning we have $m(t) = 0$, and thus $M(t) = 0$.

Finally, at the end of epoch $t$, the buffer state is given by
\[
	Z(t) = B(t) - G\cdot m(t) = Z(t-1) + A(t) - M(t).
\]

There may be multiple possible matchings $m$, and even if there is only one, we are not obliged to realise it. The decisions of what matchings to realise are made by specifying a matching policy $\Phi$.

\subsection{Matching policies and stability}

A (size-based) matching policy $\Phi = (\Phi_t)_{t \in \R_{\geq 0}}$ is a family of functions where $\Phi_t$ returns $m(t)$. Naturally, we require that $\Phi$ be non-anticipative, meaning $\Phi_t$'s values may depend only on the information available at time $t$, which are the arrivals up to time $t$, the decisions made before time $t$, and possibly some independent source of randomness, should $\Phi$ be a randomised policy.

Formally speaking, let $U = (U(t))_{t \in \R_{\geq 0}}$ be a sequence of independent random variables, and $\mathcal{H}_t = \sigma(\{A(t'), U(t') \mid t' \leq t\})$ be the Borel $\sigma$-algebra generated by the arrivals $(A(t'))_{t' \leq t}$ and the randomness source $(U(t'))_{t' \leq t}$, then $\mathcal{H}$ is a filtration, to which we require that $\Phi$ be adapted.

If $\Phi_t$ depends only on $A(t)$, $Z(t)$, $U(t)$, and $t$, we say that $\Phi$ is Markovian, and if furthemore, $\Phi_t$ is Markovian but does not depend on $t$, then it has no notion of time, and we say that $\Phi$ is stationary.

As before \cite[Section 2.3]{Nguyen2026a}, we say that $\Phi$ stabilises $(G, \mu)$ if it guarantees expected finite waiting time for all items in the buffer at all time. Formally speaking, it means that for all $T \geq 0$, the time it takes for the buffer to be ``small'' is finite in expectation, meaning for some compact set $C$,
\[
	\E[\min\{t \geq 0 \mid Z(t) \in C\} \mid \mathcal{H}_T] < \infty.
\]

We have introduced in our previous works some characterisation of stability, meaning some necessary and sufficient conditions for the existence of such policy $\Phi$, but before recalling such criteria, we briefly recall the notion of online assignment policies.

\begin{remark}
	Note that in our definitions, we have not taken into acount \emph{how} the items are chosen for realised matching. In particular, it is possible that two different policies choosing different items for the same matchings, but induce the same process $Z$. Indeed, the process $Z$ is only a representation and not a characterisation of the buffer state.
	
	In case of graphs, many of the popular policies, such as Match-the-Longest and MaxWeight are size-based and Markovian, as they do not consider the exact time of arrival and treat all items within the same class as equal. However, there are also non-Markovian policies, such a First-Come-First-Match, where the order of arrival is considered.
	
	Strictly speaking, we consider here only size-based policies, but as we have seen, this does not affect stability \cite{Nguyen2026, Nguyen2026a, Nguyen2026b, Nguyen2026d}, and as we will see, nor does this affect optimality, as it was the case for graphs \cite{Nguyen2026c}.
\end{remark}

\subsection{Cost and optimality}

As in the graph case \cite{Nguyen2026c}, we consider a linear cost function represented by a positive vector $c \in \R_{> 0}^V$, where for a buffer state $Z(t)$ at time $t$, its holding cost is given by its weighted $L_1$-norm, 
\[
	\|Z(t)\|_{1, c} = \sum_{v \in V} c_v |Z_v(t)|, 
\]
which we suppress the subscript and simply write hereinafte $\|Z(t)\|_c$.

The long-run average cost is given by
\[
	\eta = \limsup_{T \to \infty} \frac{1}{T} \sum_{t = 0}^{T-1} \E[\|Z(t)\|_c].
\]
A special case is when $c_v = 1$ for all $v$, where $\|Z(t)\|_c$ is the $L_1$-norm of $Z(t)$, meaning the queue length, and $\eta$ is the long-term average queue-length.

The problem in which we are interested is to find policies aiming at realising the minimum average cost $\eta^* = \min_{\Phi} \eta$.

A priori, $\eta$ may be infinite, and if the model $(G, \mu)$ behaves badly enough, $\eta$ might be infinite for all possible policies. To avoid this case, we require that $(G, \mu)$ be stabilisable. In fact, this is sufficient to guarantee $\eta^*$ to be finite.

\begin{lemma}
	$(G, \mu)$ is stabilisable if and only if $\eta^*$ is finite.
\end{lemma}
\begin{proof}
	The ``only if'' direction is immediate; the ``if'' direction is not hard, but somewhat technical. Here, for brevity's sake, we only outline the arguments. For the first reading, the following can be skipped; for interested readers, we refer to the cited sources for notations and details.
	
	There are two approaches. In the first, we use the stability criterion using online assignment and matching processes \cite[Condition (2)]{Nguyen2026b}, use the following weighted variant of the Lyapunov function in the proof of its sufficiency \cite[Lemma 5.2]{Nguyen2026c},
	\[
		L_+ (X(t), P(t)) = \frac{1}{2} \sum_{e \in E} \sum_{u \in e} c_u \left(X_{u, e}(t) - e_u P_e(t)\right)^2,
	\]
	where at time $t$, $X_{u, e}(t)$ is the number of class-$u$ items assigned to the matching type $e$ (for more details, see the discussion on online assignment \cite[Section 2.3]{Nguyen2026b}) and $P$ is the matching process (not to be confused with the process $m$ defined above; for more details, see the discussion on matching processes \cite[Section 5]{Nguyen2026b}). Essentially, after long calculation, we find that 
	\[
		\E[\Delta L_+ \mid X(t) = x, P(t) = p] \leq - \delta |x|_c + O(1),
	\]
	where $\delta$ and the error term $O(1)$ depends only on $G$, $\|\mu\|_1$, and $\|\mu\|_2$. This gives a solution to the Poisson's inequality to bound $\eta$.
	
	In the second, we use our generalisation \texttt{HYP-NCOND} of \texttt{NCOND}. Following the proof of its sufficiency \cite[Lemma 5.1]{Nguyen2026d}, consider the cone
	\[
		\mathcal{C} = \{\omega \mid \forall e \in E, \omega_e \leq 0\}.
	\]
	Let $\{\omega^i \mid i\in I\}$ be a set of normalised (with respect to $L_\infty$-norm) vectors corresponding to the extreme rays of $\mathcal{C}$. \texttt{HYP-NCOND} says the stabilisablity of $(G, \mu)$ implies that the process $W_i(t) = \langle \omega^i, Z(t) \rangle$ is a supermartingale with strict negative drift: $(W_i(t+1) - W_i(t))_{t \in \N}$ forms a sequence of i.i.d. random variables (though they are not necessarily independent from $W_j(t+1) - W_j(t)$ for $j \neq i$), and $\E[W_i(t+1) - W_i(t)] < 0$.
	
	Whenever $W_i(t) < 0$ for all $i$, our matching policy reduces the buffer state so that $\|Z(t)\|_1 \leq \|G\|_1$, which means $|W_i(t)|$ is also uniformly bounded; in the mean time, no matchings are realised.
	
	Let $\tau_1, \tau_2, \ldots$ be the instance where $W_i(t) < 0$ for all $i$. Using renewal theory, we can bound uniformly $\E[\tau_{i+1} - \tau_i]$, which implies that
	\[
		\limsup_{T \to \infty} \frac{1}{T} \sum_{t = 0}^{T-1} |W_i(t)|
	\]
	is finite. Finally, considering $-c = (-c_u)_{u \in V}$, we trivially have that for all $e \in E$, $-c_e < 0$, so $-c \in \mathcal{C}$, meaning there exists $(\gamma^i)_{i \in I} \in \R_{\geq 0}^I$ such that $-c = \sum_{i \in I} \gamma^i \omega^i$. By triangle inequality, we have
	\[
		\|Z(t)\|_c = |\langle -c, Z(t)\rangle| \leq \sum_{i \in I} \gamma^i |\langle \omega^i, Z(t) \rangle| =  \sum_{i \in I} \gamma^i |W_i(t)|,
	\]
	thus we have $\eta$ is finite.
\end{proof}

Note that this bound is not necessarily optimal, and if we are to expect anything from the graph case, it is far from being optimal. However, $\eta^*$ is effectively approachable. This constitutes the main theorem of this article.

\begin{theorem}
	\label{theorem: main theorem}
	Under some appropriate heavy-traffic regime indexed by a parameter $\delta$, there exists a stationary policy such that its average cost $\eta$ satisfies
	\[
		\eta^* \leq \eta \leq \eta^* + O(1),
	\]
	where the regret term $O(1)$ does not depend on $\delta$.
\end{theorem}

The precise details of this heavy-traffic regime, which requires a generalised notion of bottleneck, is the subject of the next Section.

	\section{\texttt{HYP-NCOND}, bottleneck, and heavy-traffic regime}
\label{section: bottleneck}

\subsection{\texttt{HYP-NCOND} and bottleneck}

First, we recall our generalisation \texttt{HYP-NCOND} of \texttt{NCOND} to hypergraphs \cite{Nguyen2026d}. Let
\[
\mathcal{C} = \{\omega \mid \forall e \in E, \omega_e \leq 0\},
\]
\texttt{HYP-NCOND} says that $(G, \mu)$ is stabilisable if and only if for all $\omega \in \mathcal{C} \setminus \{0\}$, we have that $\langle \omega, \mu \rangle < 0$ \cite[Theorem 5.1]{Nguyen2026d}.

Let $\{\omega^i \mid i \in I\}$ be the set of vectors normalised with respect to $L_\infty$-norm and corresponding to the extreme rays of $\mathcal{C}$, meaning we can write $\mathcal{C} = \bigoplus_{i \in I} \R_{\geq 0} \omega^i$, then \texttt{HYP-NCOND} is simply equivalent to saying that $\langle \omega^i, \mu \rangle < 0$ for all $i \in I$.

In case of graphs, we see that these vectors $\omega^i$ corresponds to some independent sets $U^i$ \cite[Section 4.1]{Nguyen2026d}. In particular, if $G$ is a graph, we have that $\omega^i \in \{-1, 0, 1\}^V$, that the set $U^i = \{u \mid \omega_u^i = 1\}$ is an independent set, that $N(U) = \{u \mid \omega_u^i = -1\}$ is precisely its neighbourhood, and that $\langle \omega^i, \mu \rangle = \mu(U) - \mu(N(U))$.

\texttt{NCOND} says that $(G, \mu)$ is stabilisable if and only if for all independent sets $U$, we have $\mu(U) - \mu(N(U)) < 0$ \cite{Mairesse2016}. The set $U^* \in \arg \max_U \mu(U) - \mu(N(U))$ is the bottleneck, which we assumed to be unique in the heavy traffic regime.

Analogously, we define the bottleneck to be $\omega^* \in \arg \max_{i \in I} \langle \omega^i, \mu\rangle$. Now we ready to specify the heavy-traffic regime in which we will be working for the rest of this article. As in the graph case \cite[Assumption]{Nguyen2026c}, we have some assumptions.

\begin{assumption*}
	\hfill\\
	We consider a sequence of stabilisable matching models $(G, \mu_n)_{n \in \N^*}$.
	\begin{enumerate}
		\item We have $\delta_n = -\langle \omega^*, \mu_n\rangle > 0$ tends to $0$ as $n$ tends to infinity.
		\item There is an absolute constant $\delta_0 > 0$ such that for all $n$ large enough and for all $\omega^j \neq \omega^*$, we have $-\langle \omega^j, \mu \rangle \geq \delta_0$.
	\end{enumerate}
\end{assumption*}

As a consequence, for all $n$ large enough so that $\delta_n < \delta_0$, we have a characterisation $\omega^* = \arg \max_{\omega \in \mathcal{C}} \left\langle \frac{\omega}{\|\omega\|_\infty}, \mu \right\rangle$, since such maximum is necessarily attained at one of the extreme rays, but the second assumption makes $\omega^*$ the only possible candidate.

For convenience, for each $n$, we denote $\lambda_n \in \R_{> 0}^E$ some positive solution to the conservation equation $G \lambda_n = \mu_n$, whose existence is guaranteed by the linear algebraic criterion for stability \cite[Theorem 5.1]{Nguyen2026d}. Whenever the context is clear, we suppress the subscript $n$ for the sake of clarity.

\subsection{Structural implications of the heavy-traffic regime}

Let us start with a remark: in comparision with the assumptions of the heavy traffic regime in the graph case \cite[Assumption]{Nguyen2026c}, we see that there is no anologue of $\mu_0$ such that $\mu_n(\{v\}) \geq \mu_0$ for all $v \in N(U^*)$ and $n$ sufficiently large. This is not a mistake: in fact this assumption can be derived from the other two.

More generally, in this Subsection, we will derive some important consequences of our heavy-traffic assumptions on the structure of $G$.

To motivate such a study, let us recall briefly the general philosophy of workload relaxation, whilst deferring the exact details to the next Section. In its essence, 

The workload relaxation lends its foundation to the inventory model by Clark and Scarf \cite{Meyn2007}, with the general idea is that we project the system's state $Z(t)$ onto a one-dimensional space $W(t) = \langle \omega^*, Z(t) \rangle$. We will also have an effectively cost function $|\cdot|_c$ as a lower bound for the true cost, meaning $|W(t)|_c \leq \|Z(t)\|_c$. This effective cost represents, in a sense, the bulk of the actual cost, and we may temporarily forget the actual buffer state $Z(t)$ itself.

The process $W$, called the workload process, represents the state of the inventory: $W < 0$ means we have surplus of supply, and $W > 0$ means a surplus in demand. The general philosophy is that surplus of any kind is punished (as represented by the cost function $|w|_c$) but it is hard to build up inventory (as represented by the small drift $-\delta$), so we accept to have surplus of supply up to a certain point (as represented by a certain threshold $-\tau$) as a precautionary measure against future unexpected demand.

As such, when $W(t) \geq -\tau$, we try to decrease it as much as possible. Assume no matchings are made, we will have a drift $-\delta$; to ensure this drift, any matchings made must \emph{not} increase $W$.

Formally speaking, by definition of $\mathcal{C}$, we know that for every hyperedge $e \in E$, we have $\omega_e^* = \sum_{u \in e} \omega_u^* \leq 0$, by which we divide $E$ into two subsets:
\[
	E_0 = \{e \in E \mid \omega_e^* = 0\},
\]
and
\[
	E_- = \{e \in E \mid \omega_e^* < 0\}.
\]
Now the idea is that matchings of types in $E_0$ are always allowed, since it neither increases nor decreases the workload process $W$, but matchings of types in $E_-$ are forbidden to be realised when $W \geq -\tau$, since any such type-$e$ matching will increase $W$ by $-\omega_e^* > 0$.

To see an example, consider again the graph case, where the bottleneck $\omega^*$ is defined by some independent set $U^*$, with
\[
\omega_v^* =
\begin{cases}
	1 & \text{ if } v \in U^* \\
	-1 & \text{ if } v \in N(U^*) \\
	0 & \text{ otherwise}
\end{cases},
\]
then the edges in $E_-$ are precisele the edges $(u, v)$ where $u \in U^*$ and $v \in N(U^*)$ or vice versa, which we indeed do not realise when $W \geq -\tau$ \cite[Section 4.3]{Nguyen2026c}.

The first observation is that when $\delta$ is small enough, each vertex is contained in some hyperedge in $E_0$.

\begin{lemma}
	\label{lemma: 1st observation}
	For all $\delta$ sufficiently small, for all $u \in V$, there exists $e \in E_0$ such that $u \in e$.
\end{lemma}
\begin{proof}
	We argue by contradiction. Suppose there exists $v \in V$ such that for all $e \ni v$, we have $\omega_e^* < 0$.
	
	Let $\varepsilon = -\max_{e \ni v} \omega_e^*$ and $\alpha$ to be chosen later, as well as a new weight vector $\omega \in \R^V$ defined by
	\[
	\omega_u =
	\begin{cases}
		\omega_u^* + \varepsilon & \text{ if } u = v\\
		\omega_u^* & \text{ otherwise}.
	\end{cases}
	\]
	Now consider $\alpha \omega$, we have that for a given $e \in E$, $\omega_e = \sum_{u \in e} \omega_u \leq \omega_e^*$, so $\alpha \omega$ is still in $\mathcal{C}$. Furthermore, using the solution $\lambda$ to the conservation equation,
	\begin{align*}
		\langle \alpha \omega - \omega^*, \mu \rangle
		& = \sum_{u \in V} \mu_u \left(\alpha \omega_u - \omega_u^*\right) = \sum_{u \in V} \left(\sum_{e \ni u} e_u \lambda_e\right) \left(\alpha \omega_u - \omega_u^*\right) \\
		& = \sum_{e \in E} \lambda_e \left(\sum_{u \in e} e_u (\alpha \omega_u - \omega_u^*)\right) \\
		& = (\alpha-1) \sum_{e \in E} \left(\sum_{u \in e} e_u \omega_u^*\right) + \alpha \varepsilon \sum_{e \ni v} \lambda_e e_v.
	\end{align*}
	For the first term, we recognise
	\[
	\sum_{e \in E} \left(\sum_{u \in e} e_u \omega_u^*\right) = \sum_{u \in V} \omega_u^* \left(\sum_{e \ni u} \lambda_e e_u\right) = \sum_{u \in V} \omega_u^* \mu_u = -\delta,
	\]
	implying
	\begin{align*}
		\langle \alpha \omega - \omega^*, \mu \rangle
		& = (\alpha-1) \sum_{e \in E} \left(\sum_{u \in e} e_u \omega_u^*\right) + \alpha \varepsilon \sum_{e \ni v} \lambda_e e_v \\
		& = (1 - \alpha) \delta + \alpha \varepsilon \sum_{e \ni v} \lambda_e e_v.
	\end{align*}
	The scaling $\alpha$ is purely to have $\|\alpha \omega\|_\infty = 1$, meaning we have $\alpha = \frac{1}{\|\omega\|_\infty}$; as $\omega \in \mathcal{C}$, we have $\alpha > 0$. If $\alpha = 1$, then $\langle \alpha \omega - \omega^*, \mu \rangle > 0$ and we have a contradiction.
	
	Otherwise, whe value of $\varepsilon$ and $\alpha$ depends only on $\omega$, which is independent from $\delta$, thus for all 
	\[
		0 < \delta < \frac{\alpha \varepsilon}{|1 - \alpha|} \sum_{e \ni v} \lambda_e e_v
	\]
	we have $\langle \alpha \omega - \omega^*, \mu \rangle > 0$ which is a contradiction.
\end{proof}

The second observation is that for all $\delta$ small enough and for all $u \in V$ with positive weight $\omega_u^* \geq 0$, in fact \emph{all} hyperedges containing $u$ are in $E_0$.
\begin{lemma}
	\label{lemma: 2nd observation}
	For all $\delta$ sufficently small, for all $u$ such that $\omega_u^* \geq 0$, all hyperedges $e$ containing $u$ are in $E_0$.
\end{lemma}
\begin{proof}
	The proof is similar to that of the previous lemma. Suppose for the sake of contradiction that there eixsts some $v_+ \in V$ such that $\omega_{v_+}^* \geq 0$ and for some $e_+ \ni v_+$, we have $\omega_{e_+}^* < 0$.
	
	Denote $v_{-, 1}, \ldots, v_{-, k}$ the verticees of $e_+$ of negative weights $\omega_{v_{-, i}}^* < 0$, and $v_{+, 1}, \ldots, v_{+, \ell}$ the vertices of positive weights ($\omega_{v_{+, j}}^* > 0$) being in an hyperedge with at least one of $v_{-, 1}, \ldots, v_{-, k}$.
	
	Let $\varepsilon$ and $\alpha > 0$ be chosen later, define $\omega \in \R^V$ given by
	\[
	\omega_u = 
	\begin{cases}
		\omega_u^* (1 - \varepsilon) & \text{ if } u = v_{-, i} \text{ or } v_{+, j} \text{ for some } i \text{ or } j\\
		\omega_u^* & \text{ otherwise} 
	\end{cases}.
	\]
	Now consider $\alpha \omega$. First, for $e_+$, we have
	\[
	\omega_{e_+} = \omega_{e_+}^* - \varepsilon \sum_{u \in e_+, \omega_u^* < 0} \omega_u^*,
	\]
	which is non-positive if we choose $\varepsilon \leq \frac{\omega_{e_+}^*}{\sum_{u \in e_+, \omega_u^* < 0} \omega_u^*}$, which can be done independently from $\delta$ as it depends only on $\omega^*$. Then, for some $e \in E$, if $e$ differs from $e_+$ but contains some $v_{-, i}$, then by construction, if chosoing $\varepsilon \leq 1$, we have
	\[
	\omega_e = \sum_{u \in e} \omega_u = (1-\varepsilon) \sum_{u \in e} \omega_u^* \leq 0.
	\]
	If $e$ contains no $v_{-, i}$ but some $v_{+, j}$, then 
	\[
	\omega_e = \omega_e^* - \varepsilon \sum_{v_{+, j} \in e} \omega_{v_{+, j}}^* \leq 0,
	\]
	if we choose $\varepsilon \leq \frac{\omega_e^*}{\sum_{v_{+, j} \in e} \omega_{v_{+, j}}^*}$. Finally, if $e$ does not contain any $v_{-, i}$ or $v_{+, j}$, then its weight does not change, meaning $\omega_e = \omega_e^* \leq 0$. So by choosing $\varepsilon$ sufficiently small, we have $\omega \in \mathcal{C}$, and we can choose $\alpha > 0$ so that $\|\alpha \omega\|_\infty = 1$. Since we chose $\varepsilon \leq 1$, we have $|\omega_u| \leq |\omega_u^*|$ for all $u \in V$, so in order for $\alpha \omega$ to be $L_\infty$-normalised, we have $\alpha \geq 1$.
	
	Moreover, we now have
	\begin{align*}
		\langle \alpha \omega - \omega^*, \mu \rangle
		& = \sum_{u \in V} \mu_u \left(\alpha \omega_u - \omega_u^*\right) = \sum_{u \in V} \left(\sum_{e \ni u} e_u \lambda_e\right) \left(\alpha \omega_u - \omega_u^*\right) \\
		& = \sum_{e \in E} \lambda_e \left(\sum_{u \in e} e_u (\alpha \omega_u - \omega_u^*)\right) \\
		& = (\alpha-1) \sum_{e \in E} \left(\sum_{u \in e} e_u \omega_u^*\right) \\
		& - \alpha \varepsilon \sum_{e \in E} \lambda_e \left[\sum_{v_{-, i} \in e} e_{v_{-, }} \omega_{v_{-, i}}^* + \sum_{v_{+, j} \in e} e_{v_{+i, j}} \omega_{v_{+, j}}^*\right]
	\end{align*}
	Let $D = \sum_{e \in E} \lambda_e \left[\sum_{v_{-, i} \in e} e_{v_{-, }} \omega_{v_{-, i}}^* + \sum_{v_{+, j} \in e} e_{v_{+i, j}} \omega_{v_{+, j}}^*\right]$, we now rewrite
	\[
	\langle \alpha \omega - \omega^*, \mu \rangle = (1 - \alpha) \delta - \alpha \varepsilon D.
	\]
	For all $\delta$ sufficiently small, it is possible to choose $\varepsilon$ to have the opposite sign of $D$ and satisfy $|\varepsilon| > \frac{(\alpha-1)\delta}{\alpha |D|}$. Then, we have that $\langle \alpha \omega - \omega^*, \mu \rangle > 0$, a contradiction.
\end{proof}

A consequence of this fact is that all matching types containing $v$ with non-negative weight $\omega_v^* \geq 0$ are always allowed \emph{when} $\delta$ is sufficiently small. This is not necessarily always the case; we will hereinafter assume that $\delta$ is sufficiently small for the conclusion of these two lemmata to hold.

Throughout the proofs of these two lemmata, we have used extensively the formula
\[
	-\delta = \sum_{u \in V} \omega_u^* \mu_u = \sum_{u \in V} \omega_u^* \left(\sum_{e \ni u} \lambda_e e_u\right) = \sum_{e \in E} \lambda_e \left(\sum_{u \in e} \omega_u^* e_u\right) = \sum_{e \in E} \lambda_e \omega_e^*,
\]
and by definition, this can be reduced further as $-\delta = \sum_{e \in E_-} \omega_e^* \lambda_e$. $\omega_e^* < 0$ is fixed, so as $\delta$ tends to $0$, we have $\lambda_e$ also tends to $0$ for all $e \in E_-$. However, if we are to expect the same heavy-traffic regime as in the graph case, we might expect $\mu_u$ to be bounded from below for some vertex $u \in V$, which means that at all times, some hyperedge $e \in E_0$ must have $\lambda_e$ bounded away from $0$, though as $n$ varies, this needs not be the same hyperedge a priori.

The third observation is that for all $\delta$ small enough, in fact \emph{all} hyperedges $e \in E_0$ have $\lambda_e$ bounded from below uniformly.

\begin{lemma}
	\label{lemma: 3rd observation}
	There exists some $\lambda_0 > 0$ such that for all $\delta$ sufficiently small and for all $e \in E_0$, we have $\lambda_e \geq \lambda_0$.
\end{lemma}
\begin{proof}
	The proof is purely geometric and relies on reinterpreting $\mu$ as a point in $\R_{\geq 0}^V$, similar to the proof of the linear algebraic criterion \cite[Theorem 5.1]{Nguyen2026d}. In particular, \texttt{HYP-NCOND} states that $(G, \mu)$ is stabilisable if and only if for all $\omega \in \mathcal{C} \setminus \{0\}$, we have $\langle \omega, \mu \rangle < 0$, which means $\mu$ lies in the interior of the polar cone $\mathcal{C}^*$ of $\mathcal{C}$. By using the $\mathcal{H}$-reprensentation of the latter,
	\[
		\mathcal{C} = \{\omega \mid \forall e \in E, \omega_e \leq 0\},
	\]
	we obtain the $\mathcal{V}$-representation of the former,
	\[
		\mathcal{C}^* = \{w \mid \forall \omega \in \mathcal{C}, \langle w, \omega \rangle \leq 0\} = \bigoplus_{e \in E} \R_{\geq 0} e,
	\]
	where we interpret a hyperedge $e \in E$ as a vector $(e_v)_{v \in V} \in \R_{\geq 0}^V$. Thus we can write $\mu$ as a linear combination of $e$, which is precisely the conservation equation $\mu = \sum_{e \in E} \lambda_e e$.
	
	Now for $i \in I$, consider the set
	\[
		\mathcal{C}^*(\omega^i) = \{w \mid \langle \omega^i, w \rangle = 0\}.
	\]
	On the one hand, by definition, we can also equivalently write
	\[
		\mathcal{C}^*(\omega^i) = \left\{w \Biggm| \langle \omega^i, w \rangle = \max_{\omega \in \mathcal{C}} \left\langle \frac{\omega}{\|\omega\|_\infty}, w\right\rangle\right\}.
	\]
	On the other hand, for $w \in \mathcal{C}^*(\omega^i) \subseteq \mathcal{C}^*$, we can write $w = \sum_{e \in E} \hat{w}_e e$ for some $(\hat{w}_e)_{e \in E} \in \R_{\geq 0}^E$. This gives
	\[
		\langle \omega^i, w \rangle = \sum_{u \in V} \omega_u^* \mu_u = \sum_{u \in V} \omega_u^* \left(\sum_{e \ni u} \hat{w}_e e_u\right) = \sum_{e \in E} \hat{w}_e \omega_e^*,
	\]
	If $\hat{w}_e > 0$ for some $e \in E_-$, then for all $u \in e$, we have $\sum_{u \in e} \omega_u^* \hat{w}_u < 0$, implying $\langle \omega^i, w \rangle < 0$, so $w$ is not in $\mathcal{C}^*(\omega^i)$. As such, we must have $\hat{w}_e = 0$ for all $e \in E_-$; the equation above immediately implies that this condition is sufficient, hence we may also write
	\[
		\mathcal{C}^*(\omega^i) = \bigoplus_{e \in E_0} \R_{\geq 0} e.
	\]
	
	This necessarily defines a facet of $\mathcal{C}^*$, as $\R_{\geq 0} \omega^i$ is an extreme ray of $\mathcal{C}$.
	
	The next step is to see that $\delta^i = -\langle \omega^i, \mu \rangle$ is related to the angle distance $\langle(\mu, \mathcal{C}^*(\omega^i)) = \inf_{w \in \mathcal{C}^*(\omega^i)) \setminus \{0\}} \angle (\mu, w)$ from $\mu$, which lies in the interior of $\mathcal{C}^*$, to $\mathcal{C}^*(\omega^i)$. The angle distance is with respect to $L_2$-norm
	\[
		\angle (x, y) = \frac{\langle x, y \rangle}{\|x\|_2 \|y\|_2},
	\]
	but as all norms in $\R^V$ are equivalent, the precise choice of norm is not important.
	
	To see why, note that $\mathcal{C}^*(\omega^i)$ is of ambient dimension $(|V|-1)$, lies in a hyperplane $H$ whose normal vectors are scalar multiples of $\omega^i$. Consequently
	\[
		\angle (\mu, \mathcal{C}^*(\omega^i)) \geq \angle (\mu, H) = \frac{|\langle \mu, \omega^i\rangle|}{\|\omega^i\|_2} = \frac{\delta^i}{\|\omega^i\|_2 \|\mu\|_2}.
	\]
	In particular, for all $\omega^i \neq \omega^*$, since $-\langle \omega^i, \mu\rangle \geq \delta_0$, we have that $\angle (\mu, \mathcal{C}^*(\omega^i))$ is bounded from below uniformly.
	
	However, this also means that $\angle (\mu, e)$ is bounded from below uniformly for all $e \in E_0$, since if it gets arbitrarily small, so does $\angle (\mu, \mathcal{C}^*(\omega^i))$ for some $\omega^i \neq \omega^*$ satisfying $\omega_e^i = 0$; such a vector $\omega^i$ must exist, as $e$ is the normal vector of a supporting hyperplane of $\mathcal{C}^*$, and thus must contain more than one extreme ray. This bound translates to a uniform lower bound on $\lambda_e$ for all $e \in E_0$, as desired.
\end{proof}

\begin{remark}
	\label{remark: on extra assumption}
	To come back to the remark at the beginning of this Subsection, recall that in the graph case, the conservation inequation reads $\mu_u = \sum_{e \ni u} \lambda_e$ for all $u \in V$. As such, a corollary of Lemma \ref{lemma: 2nd observation} and \ref{lemma: 3rd observation} is that for all $u \in V$, we have $\mu_u \geq \lambda_0$ uniformly, so in particular, there is no need for this extra assumption.
\end{remark}

The fourth observation, and an important corollary, is the dimension of the span of $E_0$.

\begin{lemma}
	\label{lemma: 4th observation}
	We have $\dim \spn E_0 = |V|-1$.
\end{lemma}
\begin{proof}
	Consider a matching model $(G', \mu')$ where $G' = (V, E_0)$ and $\mu' = \sum_{e \in E_0} \lambda_e e$. This corresponds to the limit $\delta = 0$, and in particular, we have $\langle \mu, \omega^* \rangle = 0$, so $(G', \mu')$ is not stabilisable. By construction, the conservation equation admits a positive solution $\mu' = G' \lambda|_{E_0}$, so by the linear algebraic criterion for stability \cite[Theorem 5.1]{Nguyen2026d}, we must have that $G'$ is not surjective, meaning $\dim \spn E_0 < |V|$.
	
	However, consider another matching model $(G'', \mu'')$ where $G'' = (V, E_0 \cup \{e''\})$ for some $e'' \in E_-$, and $\mu'' = \sum_{e \in E_0 \cup \{e''\}} \lambda_e e$. For $\omega^i \neq \omega^*$, we have
	\[
		\langle \omega^i, \mu \rangle = \sum_{e \in E} \lambda_e \omega_e^i \leq -\delta_0.
	\]
	As noted above, we have $\lambda_e = O(\delta)$, so for $n$ sufficiently large so that $\delta$ sufficiently small, we must have $\sum_{e \in E_0} \lambda_e\omega_e^i \leq -\frac{\delta_0}{2}$, so in particular $\langle \omega^i, \mu''\rangle \leq -\frac{\delta_0}{2} < 0$.
	
	As for $\omega^*$, by construction, we have $\langle \omega^*, \mu''\rangle = -\lambda_{e''} \omega_{e''}^* < 0$. By \texttt{HYP-NCOND}, $(G'', \mu'')$ is stabilisable; by the linear algebraic criterion for stability \cite[Theorem 5.1]{Nguyen2026d}, we must have that $G'$ is surjective, meaning $1 + \dim \spn E_0 \geq \dim \spn (E_0 \cup \{e''\}) \geq |V|$.
	
	These two bounds give $\dim \spn E_0 = |V|-1$, as desired.
\end{proof}
	\section{Lower bound}
\label{section: lower bound}

\subsection{Workload process}

Once a correct generalisation of bottleneck is found, that of the workload process is immediate. Using the notation from the analysis in the graph case \cite{Nguyen2026c}, we define $W(t) = \langle \omega^*, Z(t) \rangle$, $I = -\langle \omega^*, M(t)\rangle$, and $\Delta (t) = \delta + \langle \omega^*, A(t)\rangle$, which gives
\[
	W(t+1) = W(t) - \delta + I(t+1) + \Delta(t+1),
\]
and one recognises the workload process in the form as studied by Meyn \cite[Eq (7.30)]{Meyn2007}.

By triangle inequality, we have 
\begin{align*}
	|W(t)| 
	& = \left|\sum_{v \in V} \omega^*_v Z_v(t)\right| \leq \sum_{v \in V} |\omega^*_v| Z_v(t) \\
	& \leq \frac{1}{\min_{u \in V} c_u} \sum_{v \in V} c_v Z_v(t) = \frac{1}{\min_{u \in V} c_u}\|Z(t)\|_c,
\end{align*}
but this bound can be made tighter by introducing the effective cost function $|\cdot|_c : \R \to \R_{\geq 0}$ so that $|W(t)| \leq \|Z(t)\|_c$. The idea is that if we take the long-run average
\[
	\eta_0 = \limsup_{T \to \infty} \frac{1}{T} \sum_{t = 0}^{T-1} |W(t)|_c,
\]
we have $\eta_0 \leq \eta$, and by taking minimum over all policies, $\eta_0^* = \min_{\Phi} \eta_0$, we have $\eta_0^* \leq \eta^*$. Naturally, we want the best lower bound possible, which leads us to the following definition
\[
	|w|_c = \min_{\langle \omega, z \rangle = w} \|z\|_c.
\]
This is a linear programming problem which can be solved explicitly.
\begin{lemma}
	We have
	\[
	|w|_c = \begin{cases}
		c_+ w& \text{ if } w \geq 0 \\
		-c_- w& \text{ otherwise}
	\end{cases}
	\]
	where $c_+ = \min_{\omega_u^* > 0} \frac{c_u}{\omega_u^*}$ and $c_- = \min_{\omega_v^* < 0} \frac{c_v}{-\omega_v^*}$.
\end{lemma}
\begin{proof}
	We argue for the case $w \geq 0$, with an analogous reasoning for the case $w < 0$. Calculations yield
	\begin{align*}
		\|z\|_c & = \sum_{v \in V} c_v |z_v| \geq \sum_{\omega_u^* > 0} c_u |z_u| \geq c_+ \sum_{\omega_u^* > 0} \omega_u^* |z_u| \\
		& = c_+ \sum_{\omega_u^* > 0} \omega_u^* z_u \geq c_+ \left(\sum_{\omega_u^* > 0} \omega_u^* z_u + \sum_{\omega_v^* < 0} \omega_v^* z_v\right) = c_+ w,
	\end{align*}
	with the equality occurs when $z_v = 0$ for all $\omega_v^* < 0$.
\end{proof}

\begin{remark}
	It should be noted that $c_+$ and $c_-$ are well-defined. Indeed, since $\sum_{u \in V} \omega_u^* \mu_u = -\delta < 0$, there exists $u$ such that $\omega_u^* < 0$, so $c_-$ is well-defined. Per Lemma \ref{lemma: 2nd observation}, there exists a hyperedge $e \in E_0$ containing $u$, so there must also exist $v \in e$ such that $\omega_v^* > 0$, and in particular $c_+$ is well-defined.
\end{remark}

\subsection{Workload relaxation}

Once the workload relaxation is defined, its relaxation is straightforward. Much of the following is very similar to the graph case, but since our setting is more general (for example, in the graph case, we have $\mu$ to be of finite support; this is not necessarily the case here), for the completeness' sake, we reproduce the relaxation in full.

As in the graph case, we define new process $I_1$ and $\Delta_1$ as $I$ and $\Delta$ whilst relaxing the constraints that their dynamics come from arrivals and matchings, so in particular, they may take real values, wherer $\Delta_1$ is a non-negative-valued process with i.i.d. increments and $I_1$ is a non-positive-valued process that we may control. This induces the first relaxation
\[
	W_1(t+1) = W_1(t) - \delta + I_1(t+1) + \Delta_1(t+1).
\]

Next, we relax the bounds on $I_1$: recall that its value depends on the matching collection $m(t)$, which can be arbitrarily large. Thus we remove this bound altogether, so that we define a new process $I_2$ taking \emph{arbitrary} non-positive values.

Letting $\Delta_2 = \Delta_1$, this defines the escond relaxation
\[
	W_2(t+1) = W_2(t) - \delta + I_2(t+1) + \Delta_2(t+1).
\]
For a given matching policy $\Phi$, let
\[
	\eta_1 = \limsup_{T \to \infty} \frac{1}{T} \sum_{t = 0}^{T-1} \E[|W_1(t)|_c]
\]
and
\[
	\eta_2 = \limsup_{T \to \infty} \frac{1}{T} \sum_{t = 0}^{T-1} \E[|W_2(t)|_c],
\]
the respective long-term average effective cost. Minimising over all policies, for $\eta_1^* = \min_\Phi \eta_1$ and $\eta_2^* = \min_\Phi \eta_2$, we have $\eta_2^* \leq \eta_1^* \leq \eta_0^* \leq \eta^*$.

The framework of workload relaxation by Meyn gives an exact value for $\eta_2^*$.
\begin{theorem}[{\cite[Theorem 7.4.1 and Theorem 9.7.1]{Meyn2007}}] For the process $W_2$,
	\renewcommand{\theenumi}{\roman{enumi}}%
	\begin{enumerate}
		\item under a hedging-point policy $I_2(t+1) = \max(0, -\tau - W_2(t) - \Delta_2(t+1))$, it is always positive recurrent, and the stationary distribution $\pi_\tau$ associated with the hedging point $\tau$ is a translation of that when $\tau = 0$, meaning
		\[
		\pi_\tau (w) = \pi_0(\tau + w);
		\]
		\item the average cost $\eta_2$ is finite for all $\tau$, and is given by
		\[
		\eta_2 = \int_{\R} |w|_c \pi_\tau(w) \dd w;
		\]
		\item the minimum average cost $\eta_2^*$ can be obtained via a hedging point policy $I_2(t+1) = \max(0, -\tau - W_2(t) - \Delta_2(t+1))$, where the parameter $\tau$ is unique and solves the equation
		\[
		\P_{\pi_0} (W(t) \geq \tau) = \int_{\tau}^\infty \pi_0 (w) \dd w = \left(1 + \frac{c_+}{c_-}\right)^{-1}.
		\]
	\end{enumerate}
\end{theorem}

From the point $(ii)$ of the Theorem above, we see that \emph{any} choice of hedging point incurs a cost that is only $O(1)$ away from the minimum, where the regret term $O(1)$ is absolute. As such, even though it is generally hard to solve analytically for the optimal hedging point per the point $(iii)$, this poses no difficulties in implementation.

Moreover, it also means we can choose any hedging point to approximate $\eta_2^*$. A practical way to do so is by using the diffusion heuristic \cite[Definition 7.4.1 and Theorem 7.4.4]{Meyn2007}, where 
\[
	\tau = \frac{\sigma^2}{2\delta} \log \left(1 + \frac{c_+}{c_-}\right),
\]
where 
\[
	\sigma^2 := \E[(-\delta + \Delta_2(t))^2] = \E[\langle \omega^*, A(t) \rangle^2].
\]
As we will see, this gives $\eta_2^* = c_- \tau + O(1)$, where $O(1)$ is absolute.

\begin{lemma}
	\label{lemma: bound on eta_2^*}
	We have that $\eta_2^* = c_- \tau + O(1)$ where the error term $O(1)$ is absolute.
\end{lemma}
\begin{proof}
	The proof, up to minor modification, is the same for the graph case \cite[Lemma 3.2]{Nguyen2026c}, which we reproduce for the sake of completeness. As before, we construct a function $h$ satisfying Poisson inequality, namely
	\[
		\E[h(W_2(t)) - h(W_2(t-1)) \mid W_2(t-1) = w] = -|w|_c + c_- \tau + O(1).
	\]
	First, notice that by definition of $I_2(t) = \max(0, -\tau - W_2(t-1) - \Delta_2(t))$, we have that $W_2(t) \geq -\tau$ for all $t > 0$, so without loss of generality, we may assume that $W_2(t) \geq -\tau$ for all $t$, and it suffices to construct $h$ on $[-\tau, \infty)$.
	
	Moreover, when $W_2(t-1) + \Delta_2(t) \geq -\tau$, we have $I_2(t) = 0$. Now, assume that $h$ is $\mathcal{C}^2$ and piecewise $\mathcal{C}^3$ with uniformly bounded $h'''$, the regularity of $h$ implies that for $W_2(t-1) = w \geq -\tau$, we can write
	\begin{align*}
		h(W_2(t)) - h(W_2(t-1)) 
		& = h'(w)[-\delta + \Delta_2(t)] \\
		& + \frac{1}{2} h''(w) [-\delta + \Delta_2(t)]^2 + O(|-\delta + \Delta_2(t)|^3),
	\end{align*}
	where the hidden constant in the error term is given by $\max_x |h'''(x)|$ which is absolute.
	
	Taking expectation, we note that $\E[\Delta_2] = 0$ and by H\"{o}lder's inequality, 
	\[
		\E[|-\delta + \Delta_2(t)|^3] = \E[|\langle \omega^*, A(t)\rangle|^3] \leq \|\omega^*\|_{3/2}^2 \E[\|A\|_3^3] = \|\omega^*\|_{3/2}^2 \|\mu\|_3^3
	\]
	is uniformly bounded, so in particular, 
	\[
		\E[h(W_2(t)) - h(W_2(t-1)) \mid W_2(t-1) = w] = -\delta h'(w) + \frac{\sigma^2}{2} h''(w) + O(1).
	\]
	It remains to construct $h$ such that
	\[
		-\delta h'(w) + \frac{\sigma^2}{2} h''(w) = -|w|_c + c_- \tau.
	\]
	
	To do so, we consider $h$ of the form 
	\[
	h(w) = \begin{cases}
		A_+ w^2 + B_+ w + C_+ + D_+ e^{\theta_+ w} & \text{ if } w \geq 0 \\
		A_- w^2 + B_- w + C_- + D_- e^{\theta_+ w} & \text{ if } -\tau \leq w < 0
	\end{cases},
	\]
	where $\theta_+ = \frac{2\delta}{\sigma^2} > 0$, so that the terms $C_+ + D_+ e^{\theta_+ w}$ and $C_- + D_- e^{\theta_+ w}$ are general solutions to the equation
	\[
		-\delta h'(w) + \frac{\sigma^2}{2} h''(w) = 0,
	\]
	which serve as correction terms to guarantee the regularity of $h$.
	
	On the interval $[0, \infty)$, we can assume without loss of generality that $C_+ = 0$. The third derivative is given by
	\[
		h'''(w) = D_+ \theta_+^3 e^{\theta_+ w},
	\]
	thus in order to have $h'''$ uniformly bounded, we must set $D_+ = 0$. Now we have
	\[
		-c_+ w + c_-\tau = -|w|_c + c_-\tau = -\delta (2A_+ w + B_+) + \frac{\sigma^2}{2} 2A_+,
	\]
	forcing
	\[
		A_+ = \frac{c_+}{2\delta}, B_+ = -\frac{1}{\delta} [c_- \tau - \sigma^2 A_+] = \frac{\sigma^2}{\delta^2} \frac{c_+}{2} - \frac{c_- \tau}{\delta}.
	\]
	
	Similarly, on the interval $[-\tau, 0)$, ignoring the term $C_- + D_- e^{\theta_+ w}$, we have
	\[
		c_- w + c_- \tau = -\delta (2A_- w + B_-) + \frac{\sigma^2}{2} 2A_-,
	\]
	forcing
	\[
		A_- = -\frac{c_-}{2\delta}, B_- = -\frac{1}{\delta} [c_- \tau - \sigma^2 A_-] = -\frac{\sigma^2}{\delta^2} \frac{c_-}{2} - \frac{c_- \tau}{\delta}.
	\]
	
	Continuity of $h''$ at $0$ gives $2A_+ = 2A_- + D_- \theta_+^2$, implying
	\[
		D_- = \frac{2(A_+ - A_-)}{\theta_+^2} = \frac{c_+ + c_-}{\delta \theta_+^2} = \frac{(\sigma^2)^2}{4\delta^3} (c_+ + c_-),
	\]
	which also gives continuity of $h'$ at $0$. For the continuity of $h$ at $0$, it suffices to choose an appropriate value for $C_-$.
	
	Finally, the third derivative of $h$ on the interval $[-\tau, 0)$ is given by
	\[
		h'''(w) = D_- \theta_+^3 e^{\theta_+ w} \leq D_- \theta_+^3 = \frac{2(c_+ + c_-)}{\sigma^2} = \frac{2(c_+ + c_-)}{\mu(U^*) + \mu(N(U^*))} = O(1),
	\]
	since we assume $\mu_n(U^*) + \mu_n(N(U^*))$ to be uniformly bounded away from $0$ for all $n$ large enough.
	
	With the existence of the function $h$, by telescope summing, we have
	\[
		\frac{1}{T} \sum_{t = 0}^{T-1} |W_2(t)|_c = c_- \tau + O(1) + \frac{\E[h(W_2(T)) - h(W_2(0))]}{T} \xrightarrow{T \to \infty} c_- \tau + O(1),
	\]
	and since this policy is optimal up to $O(1)$ regret, we have that $\eta_2^* = c_- \tau + O(1)$, as desired.
\end{proof}

\begin{remark}
	Here, we have used the fact that $\mu$ has finite third moment. As remarked in the derivation of \texttt{HYP-NCOND}, this condition is necessary, in the sense where without it, we might expect $\eta^* = \Omega\left(\frac{1}{\delta^2}\right)$ \cite[Section 5.2]{Nguyen2026d}.
\end{remark}

\subsection{Bounding $\eta_1^*$}

We have shown that for the process $W_2$, the hedging policy with the hedging point $\tau$ is almost optimal, but it cannot be directly applied to $W_1$, since it requires $I_2(t) = -\tau - W_2(t-1)$ whenever $W_2(t) < -\tau$, but this can be arbitrarilly small, whilst $I_1$ cannot be arbitrarily large.

In the graph case, we have shown that this is not necessary, and we still retain the almost optimality by guaranteeting that whenever $W_1(t) < -\tau$, then we have $I_1(t)$ to be somewhat large. More precisely, with the hedging policy
\[
	\E[I_1(t)] = 
	\begin{cases}
		0 & \text{ if } W_1(t-1) \geq -\tau\\
		\delta + \delta_1 & \text{ otherwise}
	\end{cases},
\]
we still obtain that $\eta_1^* = c_- \tau + O(1)$ \cite[Lemma 3.3]{Nguyen2026c}.

Now we encounter one of the two main difficulties as announced at the beginning of this article (see Section 1.3). In the graph case, when $W(t) < -\tau$, this extra non-idleness $\delta + \delta_0$ comes from the possibility of realising some matchings with high probability in one step \cite[Section 4.4]{Nguyen2026c}. However, this is not always possible in the hypergraph setting: a matching may, and most likely will, take multiple steps to be feasible.

Fortunately, there is a way to remedy this: if we can guarantee that in some $T_-$ steps, we have this extra non-idleness, then we still recover the bound $\eta_1^* = c_- \tau + O(1)$.

\begin{lemma}
	\label{lemma: bound on eta_1^*}
	Let $I_1(t) = 0$ whenever $W_1(t-1) \geq -\tau$, and $\sum_{t' = 0}^{T_- - 1} \E[I_1(t + t')] = T_- (\delta + \delta_1)$ for some fixed $T_-$, then we have $\eta_1^* = c_- \tau + O(1)$.
\end{lemma}
\begin{proof}
	The bound $\eta_1^* \geq \eta^*2 = c_- \tau + O(1)$ is immediate. The rest of the proof concerns showing $\eta_1^* \leq c_- \tau + O(1)$ by consider the hedging policy as given by $I_1$.
	
	We reuse the extension of $h$ as in the graph case \cite[Lemma 3.3]{Nguyen2026c}. In particular, for $w < -\tau$, we let
	\[
	h(w) = h(-\tau) + \frac{c_-}{\delta_1} \left[\frac{1}{2}(w + \tau)^2 + \frac{1}{\theta_-} (w + \tau) + \frac{1}{\theta_-^2} \left(1 - e^{\theta_- (w + \tau)}\right)\right]
	\]
	for some fixed $\theta_- > 0$. Then, calculations yield $h'((-\tau)^-) = h''((-\tau)^-) = 0$, and the continuity of $h$ at $-\tau$ is immediate. Moreover, we have
	\begin{align*}
		\delta_1 h'(w) + \frac{\sigma^2}{2} h''(w)
		= & \delta_1 \frac{c_-}{\delta_1} \left[(w + \tau) + \frac{1}{\theta_-} - \frac{e^{\theta_- (w + \tau)}}{\theta^-}\right] \\
		& + \frac{\sigma^2}{2} \frac{c_-}{\delta_1} \left[1 - e^{\theta_- (w + \tau)}\right] \\
		= & c_- (w + \tau) + \left[\frac{c_-}{\theta_-} + \frac{\sigma^2}{2} \frac{c_-}{\delta_1}\right] \left[1 - e^{\theta_- (w + \tau)}\right] \\
		= & c_- (w + \tau) + O(1) = c_- w + c_- \tau + O(1).
	\end{align*}
	
	Now consider a series of stopping time defined as follow: $T_0 = 0$, and $T_{i+1} = T_i + 1$ if $W_1(T_i - 1) \geq 0$, else $T_{i+1} = T_i + T_-$. Between $T_i$ and $T_{i+1}$, writing the Taylor expansion of $h$ and conditioning on $W_1(T_i - 1) = w$ we have
	\begin{align*}
		h(W_1(T_{i+1})) - h(W_1(T_i))
		& = h'(w)[W_1(T_{i+1}) - W_1(T_i)] \\
		& + \frac{1}{2} h''(w) [W_1(T_{i+1}) - W_1(T_i)]^2 \\
		& + O(|[W_1(T_{i+1}) - W_1(T_i)]|^3).
	\end{align*}
	Let us take the expectation. Since $T_{i+1} - T_i$ is uniformly bounded, togetherw with the uniform bound on the third moment of $\mu$, we have the error term is $O(1)$. For the second order term, since the increments are i.i.d. with mean $0$, this yields $\frac{\sigma^2}{2} h''(w) (T_{i+1} - T_i)$. For the first order term, by definition, this is $h'(w) \left[-\delta(T_{i+1} - T_i) + \sum_{t = T_i+1}^{T_{i+1}} \E[I_1(t)]\right]$.
	
	In sum, we have
	\begin{align*}
		&\E[h(W_1(T_{i+1})) - h(W_1(T_i)) \mid  W_1(T_i - 1) = w] \\
		= & h'(w) \left[-\delta(T_{i+1} - T_i) + \sum_{t = T_i+1}^{T_{i+1}} \E[I_1(t)]\right] \\
		& + \frac{\sigma^2}{2} h''(w) (T_{i+1} - T_i) + O(1).
	\end{align*}
	Now if $W_1(T_i - 1) \geq -\tau$, then we recover the usual equation from Lemma \ref{lemma: bound on eta_2^*}, meaning
	\begin{gather*}
		\E[h(W_1(T_{i+1})) - h(W_1(T_i)) \mid W_1(T_i - 1) = w \geq -\tau] \\
		= (T_{i+1} - T_i) \left[-\delta h'(w) + \frac{\sigma^2}{2} h''(w) + O(1)\right].
	\end{gather*}
	If, however $W_1(T_i - 1) < -\tau$, then the non-idleness gives
	\begin{gather*}
		\E[h(W_1(T_{i+1})) - h(W_1(T_i)) \mid W_1(T_i - 1) = w \geq -\tau] \\
		= (T_{i+1} - T_i) \left[\delta_1 h'(w) + \frac{\sigma^2}{2} h''(w) + O(1)\right].
	\end{gather*}
	In both cases, using the construction of $h$, we yield
	\begin{gather*}
		\E[h(W_1(T_{i+1})) - h(W_1(T_i)) \mid W_1(T_i - 1) = w]\\
		= (T_{i+1} - T_i)[-|w|_c + c_- \tau + O(1)].
	\end{gather*}
	By telescope summing and noticing that $T_i$ tends to infinity as $i$ tends to infinity with probability $1$, we have
	\begin{align*}
		\frac{1}{T_i} \sum_{t = 0}^{T_i - 1} |W_1(t)|_c
		& = c_- \tau + O(1) + \frac{\E[h(W_2(T_i)) - h(W_2(0))]}{T_i}\\
		& \xrightarrow{i \to \infty} c_- \tau + O(1),
	\end{align*}
	as desired.
\end{proof}
\begin{remark}
	\label{remark: on increasing workload}
	The proof can be generalised further by noticing that we have only use two conditions on the sequence $(T_i)_{i \in \N}$, namely $T_i$ to infinity with probability $1$ and the increments are uniformly bounded. The first condition is not restrictive: we can always have $T_{i+1} - T_i \geq 1$. The second condition can be relaxed to hold only \emph{in expectation}, meaning $\E[T_{i+1} - T_i \mid W_2(T_i - 1) = w] < \infty$ for all $w$, but this bound needs not be uniform.
\end{remark}

	\section{Upper bound : non-idling}
\label{section: non-idling}

Regarding the policy construction, from the analysis of workload relaxation, the behaviour with respect to the idleness process is clear: when $W(t-1) \geq -\tau$, we idle, meaning we try to decrease $W$ as much as possible. This is simply done by not allowing any matchings of type in $E_-$ to be realised.

However, when $W(t-1) < -\tau$, then we have to increase $W$ by realising some matchings of type in $E_-$. But the difficulty, as hinted in the proof of Lemma \ref{lemma: bound on eta_1^*}, is that we might not be able to do this in one step. Per Lemma \ref{lemma: bound on eta_1^*} and Remark \ref{remark: on increasing workload}, it suffices to do this in some finite expected time. For some arbitrary $e^* \in E_-$, let us show that if we wait long enough, the arrived items will be sufficient to form a type-$e^*$ matching.

The question now is how to do this concretly, as the topic of this Section.

If $G$ is of non-negative weights, then we may assume that $\mu_u > 0$ for all $u \in V$, since otherwise we can assume without loss of generality that class-$u$ items never arrive, and safely ignore class $u$ and the matching types $e \ni u$ using class-$u$ items. However, since $G$ is of general weight, we cannot assume that: it is possible that $\mu_u = 0$, but class-$u$ items are \emph{created} by some other matchings of type $e$ with $e_u < 0$.

To get around this issue, we reuse the notion of generalised matching types, which we developed to study the problem of stability in general-weight matchings before the introduction of \texttt{HYP-NCOND} \cite{Nguyen2026a}.

\begin{definition}[{\cite[Defintion 6.1 and 6.2]{Nguyen2026a}}]
	A generalised matching type $m$ is a sequence $(m_e)_{e \in E} \in \N^E$ to denote a collection of matchings, with $m_e$ type-$e$ matchings. We write $m_u = \sum_{e \in E} m_e e_u$. Such a matching type is said to be stabilising if for all $u \in V$, we have $m_u \geq 0$. When $m_u > 0$, we say that $m$ uses class $v$ and write $v \in m$.
\end{definition}

\begin{remark}
	We have deliberately used the same notation for generalised matching type and the matching process $m(t)$. This is because $m(t)$ can also be seen as a generalised matching type.
\end{remark}

\subsection{Reduction to generalised matching types}

The first observation is we can reduce the problem of realising type-$e^*$ matchings to that of type-$m^*$ matchings for some generalised matchings.

\begin{lemma}
	\label{lemma: existence of m^* for some e^*}
	There exists a stabilising generalised matching type $m^*$ with $m_{e^*}^* \geq 1$ for some $e^* \in E_-$.
\end{lemma}
\begin{proof}
	Suppose that for all $e \in E_-$ and for all stabilising generalised matching types $m$, we have $m_e = 0$. We know that $(G, \mu)$ is stablisable if and only if we can stabilise it with $m(t)$ being only some stabilising generalised matching types, and in fact we need precisely $|E|$ such types \cite[Theorem 7.1]{Nguyen2026a}. However, if all stabilising generalised matching types $m$ have $m_e = 0$ for all $e \in E_-$, then in fact we can stablise $(G, \mu)$ without realising any matchings of type in $E_-$.
	
	On the other hand, we have remarked (cf. Lemma \ref{lemma: 4th observation}) that the reduced matching model $(G_0, \mu)$ where $G_0 = (V, E_0)$ is not stablisable, a contradiction.
\end{proof}

Note that this is only because $G$ might take arbitrary real weights. If instead it is of non-negative weights, we can simply take $m^* = e^*$. Furthermore, in this case, we can take \emph{any} $e \in E_-$ to be $e^*$.

This idea also applies to the general-weight case, simply by extending the argument used to prove Lemma \ref{lemma: existence of m^* for some e^*}.

\begin{lemma}
	\label{lemma: existence of m^* for all e^*}
	There exists a stabilising generalised matching type $m^*$ with $m_e^* \geq 1$ for \emph{all} $e \in E_-$.
\end{lemma}
\begin{proof}
	As the proof of Lemma \ref{lemma: existence of m^* for some e^*} used the first half of the argument in the proof of Lemma \ref{lemma: 4th observation}, here we use the second half.
	
	Fix $e^* \in E_-$, and consider $G_{e^*} = (V, E_0 \cup \{e^*\})$ equiped with the arrival rate $\mu = \sum_{e \in E_0 \cup \{e^*\}} \lambda_e e$. Similar to the proof of Lemma \ref{lemma: 4th observation}, we know that $(G_{e^*}, \mu)$ satisfies \texttt{HYP-NCOND}, thus is satisfiable. As such, it must be stabilisable using only stabilising generalised matching types \cite[Theorem 7.1]{Nguyen2026a}.
	
	If, in addition to this, all such stabilising generalised matching types $m$ have $m_{e^*} = 0$, then in fact we can ignore type-$e^*$ matchings altogether. However, per the first half in the proof of Lemma \ref{lemma: 4th observation}, the matching model $(G_0, \mu)$ is not stabilisable, a contradiction.
	
	Therefore, there exists a stabilising generalised matching type $m^{e^*}$ such that $m_{e^*}^{e^*} \geq 1$. Now it suffices to take $m^* = \sum_{e^* \in E_-} m^{e^*}$, which is a stabilising generalised matching type using matchings of type $e \in E_-$ at least once for each such $e$, as desired.
\end{proof}

Now it suffices to wait so that $m^*$ is realisable. Some classes $u$ might have $\mu_u = 0$ whilst $m$ might use some simple matching type $e \in E$ with $e_u > 0$, but we will assume that this does not affect the realisability of $m$; such assumption is also implicit in the stability of $(G, \mu)$ \cite[Section 7]{Nguyen2026a}. In particular, this means that once $B(t) \geq m^*$, then type-$m^*$ matching is realisable and we may set $m(t) = m^*$. With the generalised matching types, the problem is now reduced to the case where $G$ is of non-negative weights, so in particular, we may assume that if $m_u > 0$ then $\mu_u > 0$. Intuitively, if we wait long enough, then eventually $m$ will be feasible, and the waiting time needed should be finite.

\subsection{Bound on the waiting time for a type-$m^*$ matching}

Let us consider the worst case where we start with an empty buffer $Z(0) = 0$, and bound in expectation the waiting time needed before a type-$m^*$ matching to be feasible. Denote $V' = \{u \mid \mu_u > 0\}$ and 
\[
\tau = \min \{t \mid \forall u \in V', \sum_{t' = 0}^t A_u(t') \geq m_u^*\}.
\]

For each $u \in V'$, since $\mu_u > 0$, there exists some $\varepsilon_v > 0$ such that $p_u := \P(A_u(1) \geq \varepsilon_v) > 0$. For 
\[
N_u = \left\lceil \frac{m_u^*}{\varepsilon_u} \right\rceil,
\]
if we observe at least $N_u$ instances $t'$ where $A_u(t) \geq \varepsilon_v$, then we have $\sum_{t' = 0}^t A_u(t') \geq m_v$. The number of trials needed to have $N_u$ such instances follow a negative binomial distribution with expectation $\frac{N_u}{p_u}$. This implies
\[
\E[\tau] \leq \sum_{u \in V'} \frac{\lceil m_u^* / \varepsilon_u \rceil}{p_u},
\]
as desired.

\subsection{Reservation of buffer}

To separate the need for non-idleness from the buffer management, we now segregate the buffer into two parts: a reserved buffer $R$, and the remaining buffer $B$. For consistency, we have $B(t) = Z(t-1) + A(t) - R(t)$.

Our matching policy will take the form as follow:
\begin{enumerate}
	\item If $W(t-1) \geq -\tau$, we direct the arriving items to the general buffer, meaning $R(t) = R(t-1)$ and $B(t) = Z(t-1) + A(t)$. Otherwise, if $R(t-1) + A(t) \geq e$ for some $e \in E_-$, let
	\[
	R(t) = \min\{R(t-1) + A(t) - e, 0\},
	\]
	and
	\[
	B(t) = Z(t-1) + \max\{R(t-1) + A(t) - e, 0\}
	\]
	meaning we 
	\begin{itemize}
		\item direct the arriving times to the reserved buffer,
		\item realise a matching of type $e \in E_-$, 
		\item then reallocate the remaining items to the general buffer $B$.
	\end{itemize}
	Otherwise, we simply direct the arriving times to the reserved buffer, so $R(t) = R(t-1) + A(t)$ and $B(t) = Z(t-1)$.
	
	\item We manage the buffer $B$ at will.
\end{enumerate}

It is clear that the reserved buffer $R$ has uniformly bounded size, thus contributes only $O(1)$ to the average cost. The construction of an assympotically optimal policy lies in the management of $B$, which is the topic of the next Section. From now on, we may safely ignore the requirement of non-idleness when $W(t-1) < -\tau$.
	\section{Upper bound: cost inefficiency}
\label{section: cost inefficiency}

With workload relaxation technique, we have obtained a sufficient condition for the ildeness process $I$ in order for the long-term average cost (at least in terms of effective cost for the workload process $W$) to be asymptotically optimal, being $c_- \tau + O(1)$.

What remains, and what is the hardest part - as it was in the graph case - is to construct such a policy satisyfing this condition, as well as a ``certificate'' saying that the actual long-term average cost is roughly $c_- \tau + O(1)$.

This constitutes the second of the two main difficulties as mentioned at the beginning of this article (see Section 1.4). In the graph case, this step was done whilst relying heavily on the combinatorial interpretation of the bottleneck, and thus of how to control $I$. This argument is intrinsically combinatorial, and as we do not have such an interpretation in this case, it is not generalisable.

In this Section, for the sake of clarity, we will assume that $G$ has non-negative weights; this is not restrictive, and we will show a reduction from the general-weight case allows an analogous analysis. We will denote by $z \in \R^V$ a generic buffer state, and $w = \langle \omega^*, z \rangle$ the corresponding workload. For a vector $x \in \R^V$ and $v \in V$, we will denote $x^v \in R^{V \setminus \{v\}}$ the vector $x$ with $v$-entry removed; similarly, for a matrix $L \in \R^{V \times E}$, we will denote $L^v \in \R^{(V\setminus\{v\}) \times E}$ the matrix $L$ with the row $v$ removed.

\subsection{Cost inefficiency}

From the analysis of the workload process in Section \ref{section: lower bound}, we have constructed a function $h$ non-negative satisyfing roughly the relation
\[
	\E[\Delta h(W) \mid W(t-1) = w] = -|w|_c + c_- \tau + O(1).
\]
\emph{If} we can somehow construct $f$ non-negative satisfying
\[
	\E[\Delta f(Z) \mid Z(t-1) = z] \leq -\|z\|_c + c_- \tau + O(1),
\]
then $f$ is a solution to the Poisson inequality. In particular, this will immediately imply that $\eta \leq c_- \tau + O(1)$.

Thus the problem now lies in the difference $\|z\|_c - |w|_c$, which we call the cost inefficency: it is the gap between the actual cost and the effective cost imposed on the workload. If we could somehow guarantee that it remains bounded at all time, then it suffices to take $f = h$. However, this is not possible. 

In the graph case, the trick was to modify $f(z)$ by adding a term $K[\|z\|_c - |w|_c]^2$ for some absolute $K > 0$, and construct a matching policy that decreases $\|z\|_c - |w|_c$ by at least an absolute amount $\varepsilon > 0$ whenever the cost inefficency is too large, meaning larger by an absolute constant $C > 0$. Roughly speaking, this mechanism drags the cost inefficency down, so that it remains bounded in some sense. The term $K[\|z\|_c - |w|_c]^2$ is precisely to quantify this effect.

This decrease in cost inefficency is made by matchings of types in $E_0$: such matchings decreases the cost, but leave the workload process, and thus the effective cost, unchanged. However, this could be done only in the unweighted graph case, where matchings are formed between 2 items. In our setting, multiple items of multiples classes might be needed for a matching, so this one-step analysis is inadequate.

To circumvent this, we use a stopping-time argument similar to that of Lemma \ref{lemma: bound on eta_1^*}, used to extend the framework of workload relaxation to multiple steps.

Specifically, we will construct a sequence of stopping time $(T_n)_{n \in \N}$ such that
\begin{enumerate}
	\item $(T_n)_{n \in \N} \in \N^\N$ is increasing;
	\item $\|Z(T_n)\|_c - |W(T_n)|_c$ is bounded \emph{uniformly} for all $n$;
	\item $\E[T_n - T_{n-1} \mid \mathcal{H}_{T_{n-1}}]$ is bounded \emph{uniformly} for all $n$;
	\item $\E[(T_n - T_{n-1})^2 \mid \mathcal{H}_{T_{n-1}}]$ is bounded \emph{uniformly} for all $n$.
\end{enumerate}
Then, we require that the matchings be realised only at time $T_n$ for some $n \in \N$.

To see why this suffices, assume we have a matching policy satisfying the condition above, in addition to that on the idleness process, as required by Lemma \ref{lemma: bound on eta_1^*}. For the rest of this Subsection, we will condition on $T_n$ tending to infinity as $n$ tends to infinity.

For $T_n < t < T_{n+1}$, we have
\begin{align*}
	\|Z(t)\|_c - |W(t)|_c
	= & \left[\|Z(T_n)\|_c - |W(T_n)|_c\right] \\
	& + \left[\|Z(t)\| - \|Z(T_n)\|_c\right] \\
	& + \left[|W(T_n)|_c - |W(t)|_c\right].
\end{align*}
By the fact that no matchings are realised between $T_n$ and $T_{n+1}$, we have
\begin{align*}
	\E\left[\|Z(t)\|_c - \|Z(T_n)\|_c \mid \mathcal{H}_{T_n}\right]
	& = \E\left[\sum_{t' = T_n + 1}^t \|A(t)\|_c \mid \mathcal{H}_{T_n}\right] \\
	& \leq \|c\|_\infty \E\left[\sum_{t' = T_n + 1}^t \|A(t)\|_1 \mid \mathcal{H}_{T_n}\right] \\
	& \leq \|c\|_\infty (t - T_n) \|\mu\|_1,
\end{align*}
and similarly for $W$, we have
\begin{align*}
	& \E\left[\left||W(t)|_c - |W(T_n)|_c\right| \mid \mathcal{H}_{T_n}\right] \\
	\leq & \max(c_+, c_-) \cdot \E\left[\sum_{t' = T_n + 1}^t |\langle \omega^*, A(t)\rangle| \mid \mathcal{H}_{T_n}\right] \\
	\leq & \max(c_+, c_-) \cdot \|\omega^*\|_\infty \E\left[\sum_{t' = T_n + 1}^t \|A(t)\|_1 \mid \mathcal{H}_{T_n}\right] \\
	= & \max(c_+, c_-) \cdot (t - T_n) \|\mu\|_1.
\end{align*}

By the finite first moment of $\mu$, we have
\begin{align*}
	& \E\left[\sum_{t = T_n}^{T_{n+1} - 1} \|Z(t)\|_c - |W(t)|_c \Biggm| \mathcal{H}_{T_n}\right] \\
	= & \E[T_{n+1} - T_n \mid \mathcal{H}_{T_{n-1}}] \cdot \left[\|Z(T_n)\|_c - |W(T_n)|_c\right] \\
	& + O(\E[(T_{n+1} - T_n)^2 \mid \mathcal{H}_{T_n}])
\end{align*}
By Condition 1, $\|Z(T_n)\|_c - |W(T_n)|_c = O(1)$ uniformly. By Condition 3, $\E[T_{n+1} - T_n \mid \mathcal{H}_{T_{n-1}}] = O(1)$ uniformly. By Condition 4, $\E[(T_{n+1} - T_n)^2 \mid \mathcal{H}_{T_n}] = O(1)$ uniformly, so this sum is $O(1)$ uniformly.

Then,
\[
	\E\left[\sum_{t = 0}^{T_n - 1}  \|Z(t)\|_c \Biggm| T_n\right] = \E\left[\sum_{t = 0}^{T_n - 1} |W(t)|_c \Biggm| T_n\right] + O(T_n),
\]
implying
\begin{align*}
	\limsup_{T \to \infty} \frac{1}{T} \sum_{t = 0}^{T-1} \E\left[\|Z(t)\|_c\right] = 
	& = \limsup_{n \to \infty} \E\left[\frac{1}{T_n} \sum_{t = 0}^{T_n -1}\|Z(t)\|_c\right] \\
	& = \limsup_{n \to \infty} \E\left[\frac{1}{T_n} \sum_{t = 0}^{T_n -1}|W(t)|_c + O(1)\right] \\
	& \leq \limsup_{n \to \infty} \E\left[\frac{1}{T_n} \sum_{t = 0}^{T_n -1}|W(t)|_c\right] + O(1) \\
	& = \limsup_{T \to \infty} \frac{1}{T} \sum_{t = 0}^{T-1} \E\left[|W(t)|_c\right] + O(1) \\
	& = c_- \tau + O(1).
\end{align*}

\subsection{Stopping time}

It remains to construct such stopping times $T_n$ and a matching policy. Let $T_0 = 0$, and assume without loss of generality that $Z(0) = 0$. Consider the buffer after the arrivals but before the matchings $B(t) = b$ at time $t$, assume that $W(t) = w \geq 0$.

By the linear algebraic criterion \cite[Theorem 5.1]{Nguyen2026d}, we have that the incidence matrix $G$ is surjective, so there exists $\beta = (\beta_e)_{e \in E}$ such that $b = \sum_{e \in E} \beta_e e$. Suppose we realise a matching collection $\gamma = (\gamma_e)_{e \in E_0}$; since $w \geq 0$, we are require to idle, meaning no matchings of type in $E_-$ are realised.

After such a matching collection realised, the cost inefficiency is now 
\[
	\sum_{e \in E_0} c_e (\beta_e - \gamma_e) + \sum_{e \in E_-} \beta_e (c_e - c_+ \omega_e^*).
\]
We denote $\chi_e = \beta_e - \gamma_e$ for the ``residual'' after realising the matchings. Strictly speaking, $\gamma_e$ must take non-negative value, but suppose we relax this constraint, then the feasiblity of matchings just means that for each $u \in V$, we have the number of matched items must not exceed $B_u(t)$, meaning
\[
	\sum_{e \in E_0} e_u (\beta_e - \gamma_e) + \sum_{e \in E_-} e_u \gamma_e \geq 0 \Leftrightarrow \sum_{e \in E_0} e_u \beta_e \geq - \sum_{e \in E_-} e_u \gamma_e.
\]

We now have a linear programming problem.

\begin{equation}
	\label{eq: LP1}
	\begin{array}{ll@{}l}
		\text{minimise} & \displaystyle\sum_{e \in E_0} c_e \chi_e + \sum_{e \in E_-} \beta_e (c_e - c_+ \omega_e^*) & \\
		\text{subject to} & \displaystyle\sum_{e \in E_0} e_u \chi_e \geq - \sum_{e \in E_-} e_u \beta_e, & \quad u \in V
	\end{array}
\end{equation}
The objective function is the cost inefficiency, so the optimal value is at least $0$. What is remarkable is that it is \emph{exactly} $0$.

\begin{lemma}
	For \eqref{eq: LP1}, the optimal value is $0$.
\end{lemma}
\begin{proof}
	We know that \eqref{eq: LP1} is feasible since $\chi_e = \beta_e$ is a feasible solution corresponding to no matchings realised. An optimal solution $\chi^*$ of \eqref{eq: LP1} therefore exists, for which some constraints will be tight.
	
	Let $G_0 = (V, E_0)$ be the sub-hypergraph induced by the edges in $E_0$ and $x = (x_u)_{u \in V}$ be given by $x_u = -\sum_{e \in E} e_u \beta_u$, we look at the equation $G_0 \chi = x$. There are $|V|$ variables, but $\rank G_0 = |V|-1$, so there might not be solutions to this sytem, but we may remove a linear equation to obtain a consistent linear system. Let $G_0^v$ and $x^v$ be $G_0$ and $x$ but removing the row/entry corresponding to $v$ for some $v \in V$, then the system $G_0^v \chi^* = x^v$ is solvable when $\det(G_0^v) \neq 0$.
	
	Let $g_v = (-1)^{v + 1} \det(G_0^v)$ be the adjugate of $G_0$, we have $\sum_{v \in V} g_v = \det(G_0) = 0$, so $g_v \in \ker G_0$.
	
	However, by definition, we have that $\omega_e^* = 0$ for all $e \in E_0$, which means that $G_0 \omega^* = 0$, so $\omega^*$ is in $\ker G_0$. By Lemma \ref{lemma: 4th observation} and rank-nullity theorem, we have $\nul G_0 = 1$, so in fact $\omega^*$ and $g_v$ are colinear. As both are non-zero, $g_v \neq 0$ if and only if $\omega_v^* \neq 0$.
	
	Now take $v_+ \in V$ such that $\frac{c_{v_+}}{\omega_{v_+}^*} = c_+$, then $\omega_{v_+}^* \neq 0$, so for $G_0^+ = G_0^{v_+}$ and $x^+ = x^{v_+}$, the system $G_0^+ \chi = x^+$ has a unique solution, which we take to be $\chi^*$. By construction, all constrainst except that of $v$ are tight, so $\chi^*$ is a candidate optimal solution.
	
	Next, to see why it is indeed an optimal solution, it suffices to interpret $\sum_{e \in E_0} e_u \chi_e^* + \sum_{e \in E_0} e_u \beta_e$ for $u \in V$ as the number of remaining class-$u$ items after ``realising'' the matchings; here the word ``realising'' is to be understood in a general sense since $\gamma_e = \beta_e - \chi^*_e$ needs not be integer. Nonetheless, suppose that fractional matchings are allowed, we have the resulting cost inefficiency to be
	\[
		\sum_{u \in V} (c_u - c_+ \omega_u^*) \left[\sum_{e \in E_0} e_u \chi_e^* + \sum_{e \in E_0} e_u \beta_e\right].
	\]
	In this sum, for all $u \neq v_+$, the factor in square bracket is $0$, and for $u = v_+$, the factor in the parentheses is $0$. Therefore, the objective function evaluated at $\chi^*$ is $0$.
	
	Finally, to see why $\chi^*$ is a feasible solution, it remains to check the constraint regarding $v_+$. We have that $\omega_{v_+}^*$, $c_+$, and $c_{v_+}$ are all positive. If we replace $c_+$ by a smaller constant, say $c' = \frac{c_+}{2}$, we will have that $\|z\|_c \geq c_+ w \geq c' w$ since $w \geq 0$. Expanding $\|z\|_c - c' w$ gives
	\begin{align*}
		0 & \leq \|z\|_c - c' w = \sum_{u \in V} (c_u - c' \omega_u^*) \left[\sum_{e \in E_0} e_u \chi_e^* + \sum_{e \in E_0} e_u \beta_e\right]\\
		& = (c_{v_+} - c' \omega_{v_+}^*) \left[\sum_{e \in E_0} e_{v_+} \chi_e^* + \sum_{e \in E_0} e_{v_+} \beta_e\right],
	\end{align*}
	where the second equality is because all other constraints are tight. But we know that $c_{v_+} - c' w \geq c' w > 0$, so this implies 
	\[
		\sum_{e \in E_0} e_{v_+} \chi_e^* \geq -\sum_{e \in E_0} e_{v_+} \beta_e,
	\]
	as desired.
\end{proof}

This means that for $b^+ = b^{v_+}$, there exists $\gamma^* = (G_0^+)^\intercal \left[G_0^+ (G_0^+)^\intercal\right]^{-1} b^+$ such that 
\[
	\sum_{e \in E_0} c_e \gamma_e^* = \sum_{e \in E_0} c_e \beta_e + \sum_{e \in E_-} \beta_e (c_e - c_+ \omega_e^*) = w.
\]
Now \emph{if} $\gamma^* \geq 0$ \emph{and} $G$ is of non-negative weights, then we may round it down to obtain a feasible matching collection, where we set 
\[
	m_e(t) = \lfloor \gamma_e^* \rfloor.
\]
This would immediately imply that
\[
	\|Z(t)\|_c - |W(t)|_c = \sum_{e \in E_0} c_e (\gamma_e^* - \lfloor \gamma_e^*\rfloor) \leq \sum_{e \in E_0} c_e = O(1).
\]

Now what would happen if $w < 0$?

The equation 
\[
	\sum_{e \in E_0} c_e \gamma_e^* = \sum_{e \in E_0} c_e \beta_e + \sum_{e \in E_-} \beta_e (c_e - c_+ \omega_e^*)
\]
remains valid, but this now equals
\[
	\left(\sum_{e \in E} c_e \beta_e\right) - c_+\left(\sum_{e \in E} \beta_e \omega_e^*\right) = \|b\|_c - c_+ w = \|b\|_c + \frac{c_+}{c_-} |w|_c.
\]
By a similar argument, setting $m_e(t) = \lfloor \gamma_e^* \rfloor$, which is still a feasible matching collection, yields
\[
	\sum_{e \in E_0} c_e \geq \|Z(t)\|_c + \frac{c_+}{c_-} |w|_c \geq \|Z(t)\|_c - |W(t)|_c.
\]
So in fact, we might always take $m(t) = \lfloor \gamma^* \rfloor$ whenever $\gamma^* \geq 0$, regardless of the sign of $w$.

\begin{remark}
	This highlights the fact that reducing the cost inefficiency and controlling the workload process do not hinder one another, but are two orthogonal tasks. Readers might draw similarites with the graph case, where a similar phenomenon occurs: we always kept the cost inefficency bounded at all time regardless of the workload process, although through a different mechanism.
\end{remark}

This suggests setting 
\[
	T_n = \min\left\{t > T_{n-1} \Biggm| (G_0^+)^\intercal \left[G_0^+ (G_0^+)^\intercal\right]^{-1} b^+ \geq 0 \right\},
\]
where we denote $b = Z(T_{n-1}) + \sum_{k = T_{n-1} + 1}^t A(t)$. But we should take into account the case $W(t) < 0$ as well, for if we are to follow the dynamics of workload process, most of the time it will hover around $-\tau$, and it might take a long time to obtain $\gamma^+ \geq 0$.

Fortunately, the argument in the case $W < 0$ is analogous. In particular, let $v_-$ be such that $\frac{c_{v_-}}{-\omega_{v_-}^*} = c_-$, $G_0^- = G_0^{v_-}$, and $b^- = b^{v_-}$, then there exists $\gamma^* = (G_0^-)^\intercal \left[G_0^+ (G_0^-)^\intercal\right]^{-1} b^-$ such that 
\[
	\sum_{e \in E_0} c_e \gamma_e^* = \sum_{e \in E_0} c_e \beta_e + \sum_{e \in E_-} \beta_e (c_e + c_- \omega_e^*) = w,
\]
to which the same argument above applies.

To account for both cases of the sign of $w$, we can set
\[
	T_n = \min\left\{t > T_{n-1} \Biggm| \gamma^+ \geq 0 \vee \gamma^- \geq 0\right\},
\]
where 
\[
	\gamma^+ = (G_0^+)^\intercal \left[G_0^+ (G_0^+)^\intercal\right]^{-1} b^{v_+},
\]
and similarly, 
\[
	\gamma^- = (G_0^-)^\intercal \left[G_0^- (G_0^-)^\intercal\right]^{-1} b^{v_-},
\]
with $b = Z(T_{n-1}) + \sum_{k = T_{n-1} + 1}^t A(t)$.

From this construction, we have that the policy only matches at time $T_k$ for $k \in \N$ and that Condition 1 and Condition 2 are satisfied. It thus remains to verify Condition 3 and Condition 4.

\subsection{Bounding $\E[T_n - T_{n-1} \mid \mathcal{H}_{T_{n-1}}]$}

The argument in this section is very similar to the one used to bound the performance of stopping-time matching policy induced by \texttt{HYP-NCOND} \cite[Section 5.2]{Nguyen2026d}.

Assume without loss of generality that $n = 1$. Let 
\[
	\tau_+ = \min\{t > 0 \mid \gamma^+ \geq 0\},
\]
and
\[
	\tau_- = \min\{t > 0 \mid \gamma^- \geq 0\},
\]
we have $T_1 = \min \{\tau_+, \tau_-\}$, implying $\E[T_1] \leq \min(\E[\tau_+], \E[\tau_-])$.

We will first condition on $A(1)$, and show that when $w = \langle \omega^*, Z(0) + A(1) \rangle \geq 0$, then $\E[\tau_+] = O(1)$ is uniformly bounded. An analogous argument for the case $w < 0$ shows that $\E[\tau_-] = O(1)$ is also uniformly bounded, completing the bound on $\E[T_1]$.

Consider the hypergraph given by $G_0^+ = (V \setminus \{v_+\}, E_0)$. By Lemma \ref{lemma: 4th observation}, we have that $|V \setminus \{v_+\}| = |V| - 1 = \dim \text{span} E_0$, so $G_0^+$ is surjective. For $u \in V \setminus \{v_+\}$, we have
\[
	\mu_u = \sum_{e \in E_0} \lambda_e e_u + \sum_{f \in E_-} \lambda_f f_u.
\]
Let $\nu_u = \sum_{f \in E_-} \lambda_f f_u$. Since $\delta = \sum_{f \in E_-} \lambda_f (-\omega_f^*)$, we have $\lambda_f = O(\delta)$ uniformly, implying $\|\nu\|_\infty = O(\delta)$. Since $G_0^+$ is surjective, there exists $\kappa$ such that $G_0^+ \kappa = \nu$, and moreover, we can choose $\kappa$ such that $\|\kappa\|_\infty = O(\delta)$ where the hidden constant is absolute. This allows us to write
\[
	\mu_u = \sum_{e \in E_0} (\lambda_e + \kappa_e) e_u,
\]
where $\lambda_e + \kappa_e > \frac{\lambda_e}{2} > 0$ for all $\delta$ sufficiently small, per Lemma \ref{lemma: 3rd observation}. Thus, the conservatioin equation $G_0^+ x = \mu|_{V\setminus\{v_+\}}$ admits a positive solution, so the matching model $(G_0^+, \mu|_{V\setminus\{v_+\}})$ is stablisable.

Now let us see $\gamma^+$ as a solution of $G_0^+ \gamma^+ = b^{v_+}$. Let $\{\omega_+^i \mid i \in I^+\}$ be the normalised extreme rays of the cone
\[
	\mathcal{C}^+ = \left\{\omega \in \R^{V \setminus \{v_+\}} \mid \forall e \in E_0, \omega_e \leq 0\right\},
\]
then $\gamma^+ \geq 0$ is equivalent to $\langle b^{v_+}, w_+^i \rangle \leq 0$ for all $i \in I^+$. Define
\[
	W_i^+(t) = \left\langle Z^{v_+}(0) + \sum_{t' = 1}^t A^{v_+}(t), w_+^i \right\rangle
\]
we write
\[
	\tau_+ = \min \left\{t > 0 \mid \forall i \in I^+, W_i^+(t) \leq 0\right\},
\]
then 
\[
	\{\tau_+ > k\} \subset \bigcup_{i \in I^+} \{W_i^+(k) > 0\}.
\]
The union bound gives
\[
	\P(\tau_+ > k) \leq \sum_{i \in I_+} \P(W_i^+(k) > 0),
\]
implying 
\[
	\E[\tau_+ \mid A(1)] \leq \sum_{k = 0}^\infty \sum_{i \in I_+} \P(W_i^+(k) > 0 \mid A(1)).
\]

Now fix $i \in I^+$, and consider $\sum_{k = 0}^\infty \P(W_i^+(k) > 0 | A(1))$.

Since $(G_0^+, \mu|_{V \setminus\{v_+\}})$ is stabilisable, by \texttt{HYP-NCOND}, we have that $-\delta_i^+ = \langle A^{v_+}(t), \omega_i^+\rangle < 0$. Define $z_i = \langle \omega_+^i, Z^+(0) + A^+(1)\rangle$, $\xi_i(k) = \Delta W_i^+(k) + \delta_i^+$, and $T_i(k) = \sum_{t = 0}^{k-1} \xi_i(t)$, we have
\[
	W_i^+(k) = z_i - k\delta_i^+ + T_i(k).
\]

For $k \geq K_i = \left\lceil \frac{2\max\{z_i, 0\}}{\delta_i^+}\right\rceil$, the event $W_i^+(k) \geq 0$ implies
\[
	T_i(k) \geq \frac{k\delta_i^+}{2},
\]
therefore
\[
	\sum_{k = K_i}^\infty P(W_i^+(k) > 0 \mid A(1)) \leq \sum_{k = K_i}^\infty \P\left(|T_i(k)| \geq \frac{k\delta_i}{2} \Biggm| A(1)\right).
\]

The variables $\xi_i(k)$ are i.i.d. and have mean $0$. By Cauchy-Schwarz inequality,
\[
	\E[|\Delta W_i^+(k)|^2] \leq \|\omega_+^i\|_2^2 \E[\|A^{v_+}(k)\|_2^2] \leq \|\omega_+^i\|_2^2 \|\mu\|_2^2,
\]
so in particular $\xi_i(k)$ has finite variance. Using a quantitative version of Hsu–Robbins–Erd\H{o}s theorem \cite[Proposition 9.1]{Berkes2026}, for some absolute constants $C_1, C_2 > 0$, we have
\[
	1 + \sum_{k = K_i}^\infty \P\left(|T_i(k)| \geq \frac{k\delta_i}{2} \Bigm| A(1)\right) \leq C_1\cdot 4 \frac{\|\omega_+^i\|_2^2 \|\mu\|_2^2}{\left(\delta_i^+\right)^2} + C_2,
\]
implying
\[
	\sum_{k = 0}^\infty P(W_i^+(k) > 0 \mid A(1)) \leq K_i + C_1\cdot 4 \frac{\|\omega_+^i\|_2^2 \|\mu\|_2^2}{\left(\delta_i^+\right)^2} + C_2.
\]
which gives
\[
	\E[\tau_+ \mid A(1)] \leq \sum_{i \in I_+} K_i + O\left(\sum_{i \in I_+} \frac{1}{\left(\delta_i^+\right)^2}\right).
\]

Fix again $i \in I_+$, we have
\[
	\delta_i = -\sum_{e \in E_0} (\omega_i^-)_e (\lambda_e + \kappa_e) > -\frac{1}{2} \sum_{e \in E_0} (\omega_i^-)_e \lambda_e = \Omega(1)
\]
for all $\delta$ sufficiently small, so in fact by the same reasoning for all $i \in I^+$, the big-$O$ term in the bound of $\E[\tau_+ \mid A(1)]$ is $O(1)$ with respect to $\delta$.

As for $K_i$, suppose at time $0$, we find $\gamma^* \geq 0$ a solution to $G_0^+ \gamma = B^+(0)$, and set $m = \lfloor \gamma^* \rfloor$. For $u \in V \setminus \{v_+\}$, the number of ``remaining'' class-$u$ items after matchings at time $0$, $Z_u(0)$, is given by
\[
	Z_u(0) = \sum_{e \in E_0} e_u (\gamma_e - \lfloor \gamma_e \rfloor) \leq \sum_{e \in E_0} e_u.
\]
The assumption on arrival process gives $\E[A_u(1)] = \mu_u$, so taking expectation with respect to $A(1)$ and by triangle inequality, we have
\[
	\E[|z_i|] \leq \|\omega_+^i\|_\infty \left(\|Z(0)\| + \E\left[\|A(1)\|_1\right]\right) \leq \|G\|_1 + \|\mu\|_1,
\]
implying $\E\left[\sum_{i \in I_+} K_i\right] = O(1)$ uniformly.

These two bounds together imply $\E[\tau_+] = O(1)$ uniformly, which implies $\E[T_1] = O(1)$ uniformly.

\subsection{Bounding $\E[(T_n - T_{n-1})^2 \mid \mathcal{H}_{T_{n-1}}]$}

The argument is very similar to the previous Subsection, except that here we replace Hsu-Robbins-Erd\H{o}s theorem with Baum-Katz theorem.

Specifically, to bound $\E[T_1^2]$, it suffices to bound $\E[\tau_+^2]$, with the same argument for $\tau_-$. Then, it suffices to bound
\[
	\sum_{k = 0}^\infty k \sum (\tau_+ > k) \leq \sum_{i \in I_+} \sum_{k = 0}^\infty k \P(W_i^+(k) > 0 \mid A(1)).
\]

Fix $i \in I^+$, and consider $\sum_{k = 0}^\infty k \P(W_i^+(k) > 0 \mid A(1))$, which we split into two sums,
\[
	\sum_{k = 0}^\infty k \P(W_i^+(k) > 0 \mid A(1)) = S_1 + S_2,
\]
with
\[
	S_1 = \sum_{\ell = 0}^{K_i - 1} \ell \P(W_i^+(\ell) > 0 \mid A(1)),
\]
and
\[
	S_2 = \sum_{k = K_i}^\infty k \P(W_i^+(k) > 0 \mid A(1)),
\]
for $K_i = \left\lceil \frac{2\max\{z_i, 0\}}{\delta_i^+}\right\rceil$.

Regarding the first sum, it is bounded by $\E\left[\sum_{i \in I_+} K_i^2\right]$. Repeating the same argument to bound $\sum_[|z_i|]$, by taking expectating with respect to $A(1)$ and by Cauchy-Schwarz inequality, we have
\[
	\E[|z_i|^2] \leq \|\omega_+^i\|_2^2 \left(\|Z(0)\|^2 + \E\left[\|A(1)\|_2^2\right]\right) \leq \|\omega_+^i\|_2^2 \left(\|G\|_2^2 + \|\mu\|_2^2\right),
\]
so $\E\left[\sum_{i \in I_+} K_i^2\right] = O(1)$ uniformly, implying $S_1 = O(1)$ uniformly.

Regarding the second sum, we still have the representation
\[
W_i^+(k) = z_i - k\delta_i^+ + T_i(k).
\]
so that for $k \geq K_i = \left\lceil \frac{2\max\{z_i, 0\}}{\delta_i^+}\right\rceil$, the event $W_i^+(k) \geq 0$ implies
\[
	T_i(k) \geq \frac{k\delta_i^+}{2},
\]
implying
\[
	\sum_{k = K_i}^\infty k P(W_i^+(k) > 0 \mid A(1)) \leq \sum_{k = K_i}^\infty k \P\left(|T_i(k)| \geq \frac{k\delta_i}{2} \Bigm| A(1)\right).
\]

The variables $\xi_i(k)$ are i.i.d. and have mean $0$. By H\"{o}lder's inequality,
\[
\E[|\Delta W_i^+(k)|^3] \leq \|\omega_+^i\|_{3/2}^2 \E[\|A^{v_+}(k)\|_2^3] \leq \|\omega_+^i\|_{3/2}^2 \|\mu\|_3^3,
\]
so in particular $\xi_i(k)$ has finite third moment. Using an inequality by Fuk and Nagaev \cite[Eq (47)]{Fuk1971} for $t = 3$, for some absolute constants $C_3, C_4 > 0$, we have
\[
	\sum_{k = K_i}^\infty k \P\left(|T_i(k)| \geq \frac{k\delta_i}{2} \Bigm| A(1)\right) \leq C_3\frac{\|\omega_+^i\|_{3/2}^2 \|\mu\|_3^3}{\left(\delta_i^+\right)^3} + C_4 \frac{\|\omega_+^i\|_2^4 \|\mu\|_2^4}{\left(\delta_i^+\right)^4},
\]
and since $\delta_i = \Omega(1)$ uniformly, we have $S_2 = O(1)$ uniformly.

The bounds on $S_1$ and $S_2$ together imply $\E[\tau_+^2] = O(1)$, which gives $\E[T_1^2] = O(1)$ uniformly, as desired.

\begin{remark}
	Here, we see that the assumption on $\mu$ having finite third moment is used once again.
\end{remark}

\begin{remark}
	Throughout this Section, the only place where we use the assumption that $G$ is of non-negative weights is to allow the rounding procedure $m_e = \lfloor \gamma_e \rfloor$ to obtain a feasible matching collection. On the one hand, this assumption is absolutely necessary to obtain such a feasible matching collection. On the other hand, one can always reduce the general-weight case to the non-negative weight case via the notion of \emph{generalised matching types} \cite{Nguyen2026a}.
	
	In particular, we can construct a matrix $N \in \N^{E \times E}$, replace the edges of $G$ with $\sum_{f \in E} N_{f, e} \cdot f$ for $e \in E$, to obtain a new matching model $(G \circ N, \mu)$ with the same complexity and stability \cite[Theorem 7.1]{Nguyen2026d}, but now non-negative-weighted, meaning for all $u \in V$ and $e \in E$, $\sum_{f \in E} N_{f, e} f_u \geq 0$.
	
	This reduction will modify the definition of $G_0$, which in turns changes that of $\gamma^+, \gamma^-$, and eventually the bound of $\E[T_n - T_{n-1} \mid \mathcal{H}_{T_{n-1}}]$ and of $\E[(T_n - T_{n-1})^2 \mid \mathcal{H}_{T_{n-1}}]$. The behaviour of the matching policy will also be different (and will be precised in the next Section), but one can carry out a similar analysis.
\end{remark}
	\section{Upper bound: policy construction}
\label{section: policy construction}

\subsection{Final matching policy}

Combining both Section \ref{section: non-idling} and Section \ref{section: cost inefficiency}, our final policy is as follow. First, we find an invertible matrix $N \in \N^{E \times E}$ such that $GN \in \R_{\geq 0}^{V \times E}$; such a matrix is effectively constructible \cite[Remark 5.1]{Nguyen2026d}. Then, we replace the hyperedges of $G$ with the generalised matching types $\sum_{f \in E} N_{f, e} f$, and assume in what follows that $G$ is of non-negative weights.

Let $v_+$ and $v_-$ be such that $\frac{c_{v_+}}{\omega_{v_+}^*} = c_+$ and $\frac{c_{v_-}}{-\omega_{v_-}^*} = c_-$. For a vector $x \in \R^V$, we write $x^+$ and $x^-$ for $x$ with row $v_+$ and $v_-$ omitted, respectively. Similarly, for $G_0 \in \R^{V \times E_0}$, we denote $G_0^+$ and $G_0^-$ as $G_0$ with row $v_+$ and $v_-$ omitted, respectively.

\begin{enumerate}
	\item If $W(t-1) \geq -\tau$, we direct the arriving items to the general buffer, meaning $R(t) = R(t-1)$ and $B(t) = Z(t-1) + A(t)$. Otherwise, if $R(t-1) + A(t) \geq e$ for some $e \in E_-$, let
	\[
	R(t) = \min\{R(t-1) + A(t) - e, 0\},
	\]
	and
	\[
	B(t) = Z(t-1) + \max\{R(t-1) + A(t) - e, 0\}
	\]
	meaning we 
	\begin{itemize}
		\item direct the arriving times to the reserved buffer,
		\item realise a matching of type $e \in E_-$, 
		\item then reallocate the remaining items to the general buffer $B$.
	\end{itemize}
	Otherwise, we simply direct the arriving times to the reserved buffer, so $R(t) = R(t-1) + A(t)$ and $B(t) = Z(t-1)$.
	
	\item Let
	\[
		\gamma^+ = (G_0^+)^\intercal \left[G_0^+ (G_0^+)^\intercal\right]^{-1} B^+(t)
	\]
	and
	\[
		\gamma^- = (G_0^-)^\intercal \left[G_0^- (G_0^-)^\intercal\right]^{-1} B^-(t).
	\] 
	If $\gamma^+ \ngeq 0$ and $\gamma^- \ngeq 0$, then $m(t) = 0$. Otherwise,
	\begin{itemize}
		\item if $\gamma^+ \geq 0$, set $m(t) = \lfloor \gamma^+ \rfloor$;
		\item if $\gamma^- \geq 0$, set $m(t) = \lfloor \gamma^- \rfloor$.
	\end{itemize}
	If $\gamma^+ \geq 0$ and $\gamma^- \geq 0$, the choice may be made arbitrarily.
\end{enumerate}

\subsection{Implementation}

All that remains to implement this policy is to find a matrix $N$, which is constructive, and the bottleneck $\omega^*$. To this, we note that finding the bottleneck $\omega^*$ is also feasible in polynomial time. Indeed, we may write the corresponding optimisation problem to which $\omega^*$ is a solution

\[
\begin{array}{ll@{}l}
	\text{maximise}  & \displaystyle\sum_{u \in V} \mu_u x_u &\\
	\text{subject to}& \displaystyle\sum_{u \in e} x_u \leq 0, & \quad e \in E\\
	&\|x\|_\infty = 1 &
\end{array}
\]

This is not strictly speaking a linear programming problem, but we can reduce it to a family of linear programming problem, indexed by $v \in V$, of type
\[
\begin{array}{ll@{}l}
	\text{maximise}  & \displaystyle\sum_{u \in V} \mu_u x_u &\\
	\text{subject to}& \displaystyle\sum_{u \in e} x_u \leq 0, & \quad e \in E\\
	& -1 \leq  x_u \leq 1, & \quad u \in V \\
	&          x_v = 1 &
\end{array}
\]
and
\[
\begin{array}{ll@{}l}
	\text{maximise}  & \displaystyle\sum_{u \in V} \mu_u x_u &\\
	\text{subject to}& \displaystyle\sum_{u \in e} x_u \leq 0, & \quad e \in E\\
	& -1 \leq  x_u \leq 1, & \quad u \in V \\
	&          x_v = -1 &
\end{array}
\]
then we normalise the optimal solution $x^*$ with respect to the $L_\infty$-norm and compare its inner product with $\mu$. The complexity, as in the graph case, is $O(V^3 E^{3/2})$.
	\section{Conclusion}
\label{section: conclusion}

Using the workload relaxation technique by Meyn \cite{Meyn2007} and our new condition \texttt{HYP-NCOND} for stability which generalises \texttt{NCOND} in the graph case \cite{Nguyen2026d}, we extend the analysis from the graph case \cite{Nguyen2026c} to obtain a matching policy asymptotically optimal with respect to the average cost criterion. The regret is uniformly bounded.

As \texttt{HYP-NCOND} is applicable to the general-weight case, this policy is also optimal in the general-weight case; the analysis only assumes that the arrival process has finite first, second, and third moment, allowing batch arrivals. On the one hand, this greatly generalises that of the graph case, where we considered the classical setting with unweighted matching graphs and individual arrival. On the other hand, the assumptions regarding the finiteness of moment, which have been previously proven to be necessary \cite[Section 5.2]{Nguyen2026d}, are also shown here to be sufficient.

Regarding the lower bound, we extend the workload relaxation to allow the increase of workload $W$ when it drops below the threshold $W(t-1) \geq -\tau$, to take place in some number of steps uniformly bounded in expectation; in contrast, the usual application of this technique requires it to be done in one step, which proves to be restrictive.

Regarding the upper bound and the policy construction, we find a new analytical approach alternative to the combinatorial one in the graph case, which depends heavily on the combinatorial interpretation of the bottleneck. As the bottlebeck is now defined as a solution to some linear programming problems, calculating it is straightforward.

The analysis is done in an appropriately defined heavy-traffic regime, with assumptions midly weaker than those in the graph case (cf. Remark \ref{remark: on extra assumption}).
	
	\bibliographystyle{ieeetr}
	\bibliography{refs}
\end{document}